\documentclass[pdflatex,sn-mathphys-ay]{sn-jnl}

\usepackage{graphicx}%
\usepackage{epstopdf}%
\usepackage{multirow}%
\usepackage{amsmath,amssymb,amsfonts}%
\usepackage{amsthm}%
\usepackage{mathrsfs}%
\usepackage[title]{appendix}%
\usepackage{xcolor}%
\usepackage{textcomp}%
\usepackage{manyfoot}%
\usepackage{booktabs}%
\usepackage{algorithm}%
\usepackage{algorithmicx}%
\usepackage{algpseudocode}%
\usepackage{listings}%
\usepackage{subcaption}

\theoremstyle{thmstyleone}%
\newtheorem{theorem}{Theorem}
\newtheorem{proposition}[theorem]{Proposition}%
\newtheorem{lemma}[theorem]{Lemma}%

\theoremstyle{thmstyletwo}%
\newtheorem{remark}{Remark}%

\theoremstyle{thmstylethree}%

\begin{document}

\title[Estimation under Parametric Assumptions on Copula-based Markov Chains]{Estimation under Parametric Assumptions on Copula-based Markov Chains}

\author*[1,2]{\fnm{Fidel} \sur{Djongreba Ndikwa}}\email{fidel.djong@yahoo.fr}

\affil*[1]{\orgdiv{Department of Operational Research}, \orgname{Higher Institute of Transport Logistics and Commerce, University of Ebolowa}, \orgaddress{\city{Ebolowa}, \country{Cameroon}}}

\affil*[2]{\orgdiv{Department of Mathematics}, \orgname{University of Caen Normandy}, \orgaddress{\city{Caen}, \country{France}}}

\abstract{In this work, we  estimate  the parameters of a stationary Markov chain generated by Type I Longla copula (Stat Pap 65:4331-4363, 2024). In particular we use approaches such as the Maximum Likelihood method to estimate the parameters of this copula, this allows us to obtain an analytical form of the variance-covariance matrix in this case. We also use the estimation method of Longla and Mous-Abou (Stat Pap 66:156, 2025), who prove under certain conditions that their estimator is better than the Maximum Likelihood estimator. Finally, we carry out a simulation study to compare the results of the different estimation methods used.}



\maketitle

\section{Introduction}\label{c4s1}

Copulas are well-known tools for understanding dependence between random variables. They offer a choice of appropriate models for the dependence between random variables independently of the selection of marginal distributions. Often, in model analysis, it is necessary to understand the dependence structure of random variables for inference purposes.\\
The importance of copulas is due to the fact that they are tools that relate univariate distributions to the joint distribution of random variables. They were first introduced in \cite{Sklar}, and in recent years they have become very important for analyzing the dependence of time series. For $n\geq 2$, an $n$-copula is a $n$-variable distribution function on $[0,1]^{n}$ with uniform margins. One of the most widely used types of copula is the $2$-copula, which is mainly used for copula-based Markov chains. By definition, a $2$-copula is a bivariate cumulative distribution function that has uniform marginal distributions on $[0,1]$. They have become very popular in financial, economic and risk management time series, as they are used to generate Markov chains with important necessary properties. For example, \cite{Ibragimov} illustrates the applications of copulas in econometric theory. The definition of a $2$-copula and related topics can be found in \cite{Nelsen}.

The problem of estimating the parameters of a given model is a central issue in statistical research. The use of copulas offers more flexible models.
We consider time-dependent data. Copulas describe the dependency between variables and create distributions for modeling multivariate correlated data. Several methods are used
and can be divided into two main groups: simultaneous and sequential. In sequential methods, the modelling problem is divided into two steps: the first step deals with identifying marginal distributions and
the second step is to define the appropriate copula for the dependency structure.
Several copulas have been constructed, such as the copulas of Joe, Clayton, Frank and Gumbel,$\cdots$ see \cite{Joe1} and \cite{Nelsen}.\\
Recently, several other copulas have been constructed using the perturbation method
(\cite{MesiarS}, \cite{Sheikhi}, \cite{LonglaDMT}, \cite{LonglaMD}, \cite{Longla4}). These recent developments have made it possible to have forms of larger and more flexible copulas. \\
Given that, in applications, knowing approximately a copula appropriate to the observed data model, perturbations of copulas are considered to get a best fit, then what estimation methods should be used to get a best fit, when the data are dependent ?

In this work, we concretely consider a particular case of copula-based Markov chains developed by \cite{Longla4} and study two different estimation methods.

\subsection{Copula theory and Markov chains}

A copula or 2-copula is a bivariate function $C:[0,1]\times[0,1]\to[0,1]$,
that satisfies the following conditions :
\begin{enumerate}
\item For all $u\in [0,1]$, $C(0,u)=C(u,0) = 0$
\item For all $u\in [0,1]$, $C(1,u)=C(u,1) =u$
\item For all $[u_1,u_2]\times[v_1,v_2] \subset [0,1]^2,$
$C(u_1,v_1)+C(u_2,v_2)-C(u_1,v_2)-C(u_2,v_1)\ge 0.$
\end{enumerate}     
Sklar's fundamental theorem, on which copulas are based, states: if $X$ and $Y$ are
random variables with joint distribution $H$ and marginal
distributions $F$ and $G$ respectively, then the function $C$
defined by $C(F(x),G(y)) =H(x,y)$ for all $x,y\in \mathbb{R}$ is a
2-copula. If the variables $X$ and $Y$ are continuous, $C(F(x),G(y))$ is 
called the copula of $(X,Y)$ and captures the dependence structure of the 
two variables and is unique (\cite{LonglaDMT} for more details). 
Some examples of well-known copulas are
the Hoeffding upper and lower bounds ($M(u,v)=\min(u,v)$,
$W(u,v)=\max(u+v-1, 0)$) and the independence copula $\Pi (u,v)=uv$.
According to \cite{LonglaDMT} and \cite{Nelsen}, the Hoeffding upper bound 
characterizes perfect positive correlation and the Hoeffding lower bound characterizes 
perfect negative correlation, while the independence copula characterizes
independence of the random variables. 

\cite{Darsow} showed that if $(X_1, \cdots, X_n)$ is a Markov chain
with consecutive copulas $(C_1, \cdots, C_{n-1})$, then the fold product given by
$$C(u,v)=C_1*C_2 (u, v)=\int^1_0 C_{1,2}(u, t)C_{2,1}(t, v)dt$$ is
the copula of $(X_1,X_3)$ and the $\star$-product given by
$$ C(u,v,w)=C_1\star C_2 (u, v,w)=\int_0^y C_{1,2}(u, t)C_{2,1}(t, w)dt$$
is the copula of $(X_1,X_2,X_3)$. The $n$-fold product of $C(u,v)$
denoted $C^n(u,v)$ is defined by the recurrence $C^{1}(u,v)=C(u,v)$,
$$C^{n}(u,v)=C^{n-1}*C(u,v).$$ 
It is also clear and well-known that derivatives of copulas with respect
to their variables exist almost everywhere. Also, if the Marginal
distribution of the stationary Markov chain is the uniform
distribution, then $C_{i,1}(u,v)$ is the transition probability from
$X_i=u$ to the set $[0,v]$ (see \cite{LonglaDMT}, \cite{LonglaP} and the references therein). 
\cite{LonglaDMT} note that, stationary Markov chains are 
defined by a marginal distribution $F$ and a copula $C$ that captures the 
strength of the dependence between any two consecutive variables of the chain. 
When the copula of the stationary Markov chain is symmetric, the chain is said to be
reversible; this means that  the distribution of the time reversed
chain is same as that of the original Markov chain and the
distribution of any set of variables along the chain is invariant to
time shifts.

\subsection{Type I Longla copula }

\cite{Longla4} calls sine-cosine copulas perturbations of the independence copula that consider the trigonometric orthonormal basis of $L^2(0,1)$ that consists of functions:\\ $\{1, \sqrt{2}\cos 2\pi kx, \sqrt{2}\sin 2\pi kx, k\in\mathbb{N^*}\}$. Theorem 2.2 of \cite{Longla4} guarantees that 
\begin{eqnarray} \label{copt}
C(u,v)=uv+\frac{1}{2\pi^2}\sum_{k=1}^\infty \frac{\lambda_k}{k^2} \sin 2\pi ku \times \sin 2\pi kv\nonumber\\ 
+\frac{1}{2\pi^2}\sum_{k=1}^\infty \frac{\mu_k}{k^2}(1-\cos 2\pi ku)(1-\cos 2\pi kv)
\end{eqnarray}
is a copula, when $\displaystyle \sum_{k=1}^{\infty} (\lvert{}\lambda_k\lvert{}+\lvert{}\mu_k\lvert{})\le 1/2$. The series \eqref{copt} also converges uniformly and absolutely on $[0,1]^2$ thanks to Weierstrass' $M$-test and the fact that the functions in the series are uniformly bounded on $[0,1]^2$ (see \cite{Longla4} for more information). In the rest of this work, we consider a stationary Markov chain whose copula $C(u,v)$ is defined by : 
\begin{eqnarray} \label{cop}
C(u,v)= uv+\frac{2\theta_1}{4\pi^2}(\cos 2\pi u-1)
(\cos 2\pi v-1) + \frac{2\theta_2}{4\pi^2}(\sin 2\pi u)(\sin 2\pi v).
\end{eqnarray}
$C(u,v)$ given by \ref{cop} is a copula if and only if the set of parameters of this copula satisfies the domain $|\theta_1|+|\theta_2|\leq \frac{1}{2}$.\\ 
This domain can be represented as follows :
\begin{figure}[H]
\centering
\includegraphics[width=0.6\linewidth]{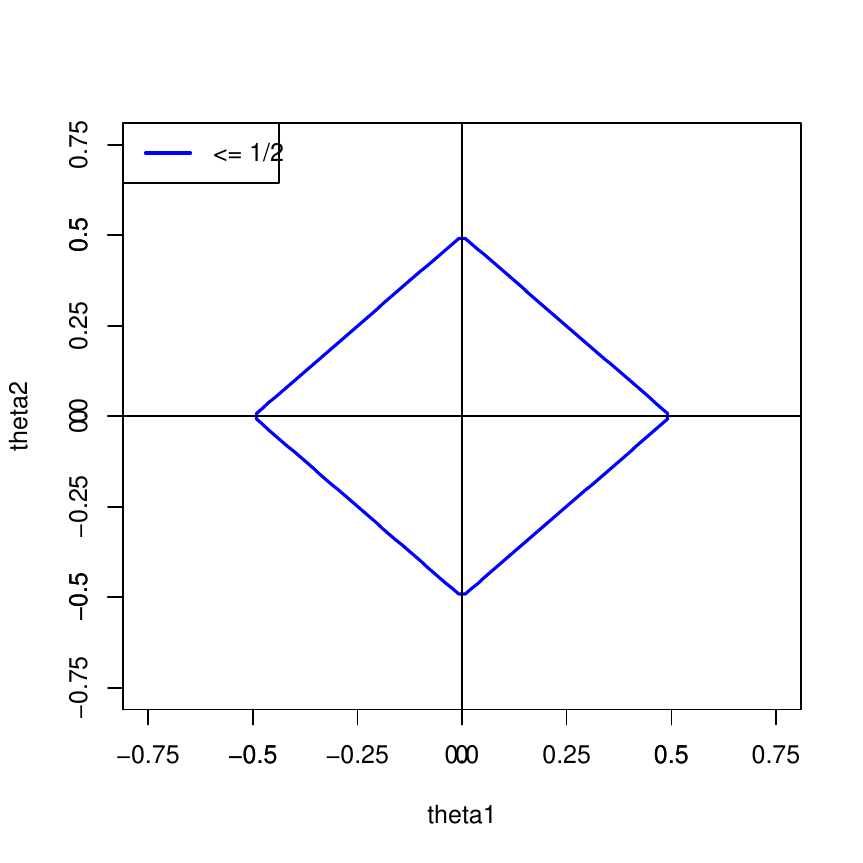}
\caption{Representation of the copula $C(u,v)$ domain contour}
\label{Fig0c4}
\end{figure}
This copula can be represented as follows on figure \ref{Fig3c4} :
\begin{figure}[H]
\centering
\begin{subfigure}[b]{0.4\linewidth}
\includegraphics[width=\linewidth]{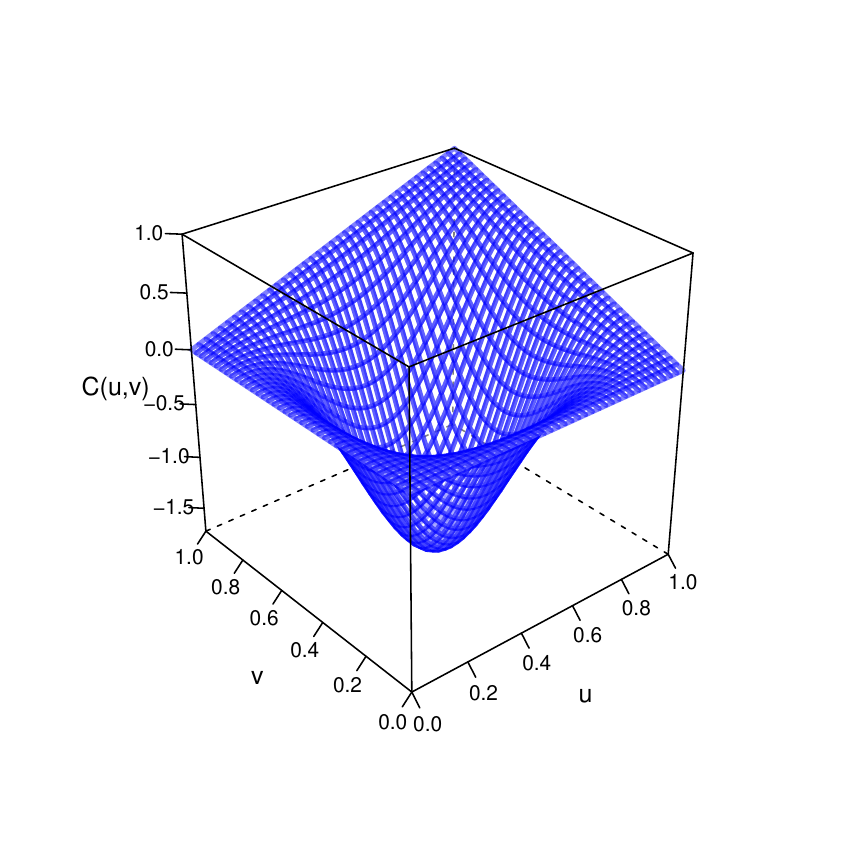}
\caption{ $\theta_1=-0.1$ and $\theta_2=0.3$} \label{Fig3c4a}
\end{subfigure}
\begin{subfigure}[b]{0.4\linewidth}
\includegraphics[width=\linewidth]{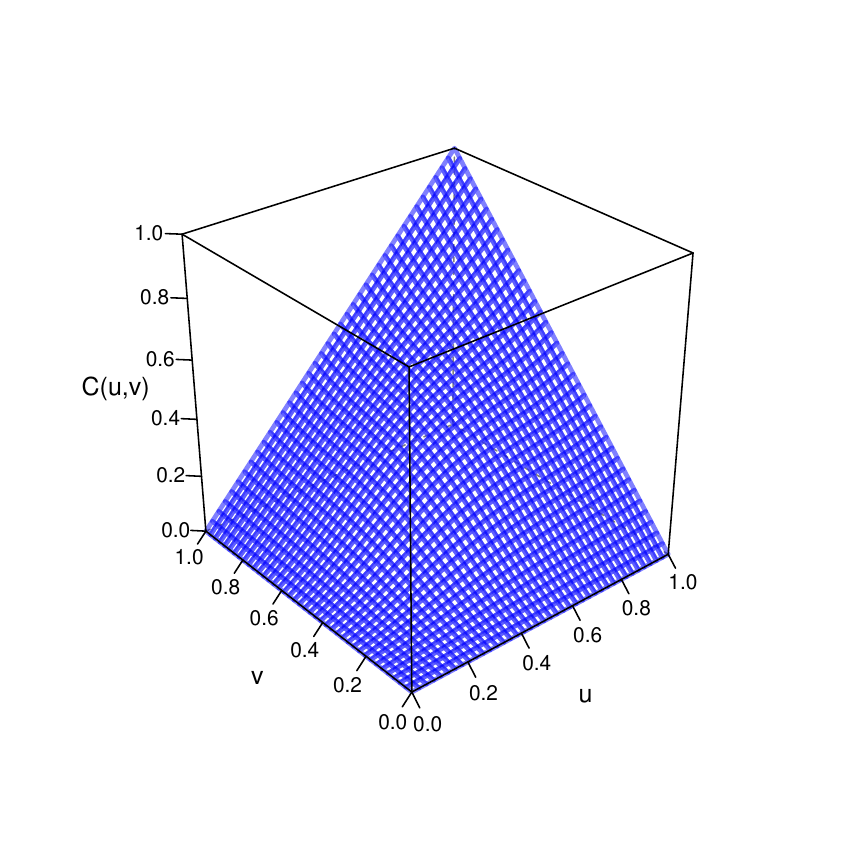}
\caption{ $\theta_1=0.004$ and $\theta_2=0.001$} \label{Fig3c4b}
\end{subfigure}
\begin{subfigure}[b]{0.4\linewidth}
\includegraphics[width=\linewidth]{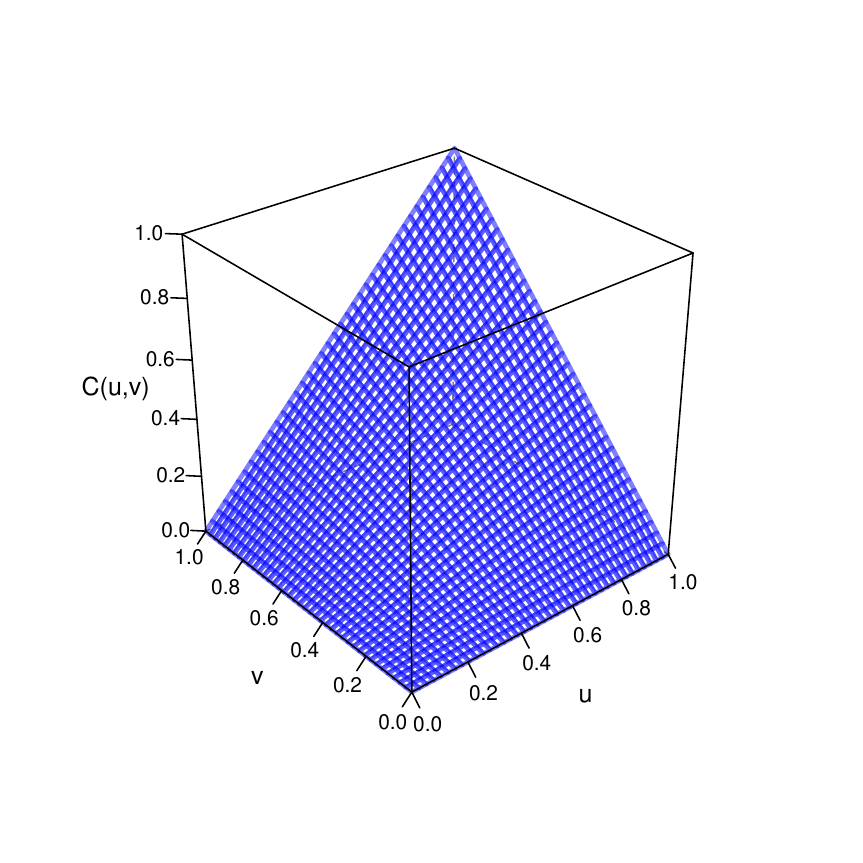}
\caption{ $\theta_1=0.001$ and $\theta_2=0.2$} \label{Fig3c4c}
\end{subfigure}
\begin{subfigure}[b]{0.4\linewidth}
\includegraphics[width=\linewidth]{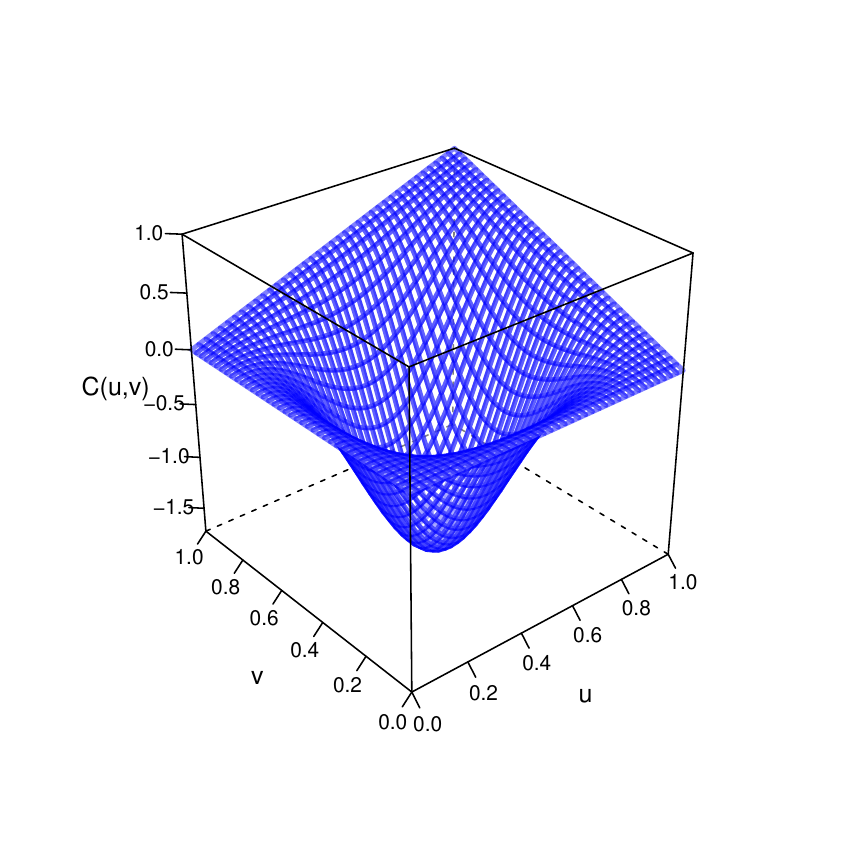}
\caption{ $\theta_1=-0.1$ and $\theta_2=0.001$} \label{Fig3c4d}
\end{subfigure}
\caption{Graph of the Copula $C(u,v)$ for some values of parameters $\theta$}
\label{Fig3c4}
\end{figure}

We can see that in the representation of these copulas, whether in graphs or contour diagrams, when the sum of the absolute values of the parameters is close to $\frac{1}{2}$ then the surface of the copula becomes more curved or more visibly dependent. We also get the same result when the parameter placing the cosine function of the copula is not close to $0$.\\
On the other hand, when the sum of the values of the copula parameters tends towards $0$, we have approximately a representation of the independence copula. The same observation is also made when the parameter in front of the sine function of the copula is close to $0$.

These facts confirm that the copula $C(u,v)$ is a perturbation of the independence copula, as demonstrated in \cite{Longla4}. It is a special case of \eqref{copt} defined as follows in \cite{Longla4}, because
taking $k=1$, we obtain \eqref{cop} which has density
\begin{eqnarray}
\label{density} c(u,v)=1 + 2\theta_1(\sin 2\pi u)(\sin 2\pi v) + 2\theta_2(\cos 2\pi u)(\cos 2\pi v).
\end{eqnarray}

\subsection{Perturbations of copulas and dependence}

Distribution functions associated with random variables are
necessary for their dependence, Because in \cite{Komornik} 
it is reminded that: The structure of dependency between random variables is
fully described by their associated distribution functions.\\
There are therefore several measures of dependence namely
the measures of concordance and dependence and linear correlation.\\
The linear correlation gives the extent to which two random variables 
groups are grouped around a linear function. Moreover \cite{Komornik} 
notes that the major flaw in the correlation 
linear is that it is non-invariant under non-linear transformations linear
monotonic random variables. See \cite{Nelsen} for more information on 
these measures of dependence. We have the Spearman's $\rho_S$ defined by 
$$\rho_S(C) = 12 \int_{0}^1\int_{0}^1
C(u,v)dudv-3. $$ The Kendall's $\tau$ is given by
$$\tau(C)=4\int_{0}^1\int_{0}^1
C(u,v)dC(u,v)-1=1-4\int_{0}^1\int_{0}^1
C_{,1}(u,v)C_{,2}(u,v)dudv.$$ 
Blomqvist's $\beta$ in terms of copulas is
given by $$\beta(C)=4C(1/2, 1/2)-1$$ and is called the medial
correlation coefficient. The Gini's $\gamma$ is the measure of
concordance difference between $C(u,v)$ and copulas $M(u,v)$ and
$W(u,v)$. It is given in terms of copulas by the formula
$$\displaystyle \gamma(C)=4\int_{0}^{1}C(u,u)+C(u,1-u)du.$$ The upper
tail dependence coefficient is given by $$\displaystyle
\lambda_U(C)=\lim_{u\to 1}\frac{1-2u+C(u, u)}{1-u}$$ and the lower
tail dependence is defined as $$\displaystyle \lambda_L(C)=\lim_{u\to
0}\frac{C(u, u)}{u}.$$ According to \cite{LonglaDMT}, these 
coefficients play an important role in establishing the limit theorems 
when there is dependence among observations. Tail dependence coefficients 
are also used in risk management. 

The Spearman's $\rho$ and Kendall's $\tau$ for this copula family have been computed and are given below.
\begin{lemma} \label{sincosl} For any bivariate population with copula $C(u,v)$ defined by \eqref{copt}, the Spearman's $\rho_S(C)$ and Kendall's $\tau(C)$ are 
\begin{eqnarray} \nonumber
\rho_S(C)=\frac{6\theta_1}{\pi^2}, \quad -\frac{3}{\pi^2}\le \rho_S(C)\leq \frac{3}{\pi^2}\\ 
\tau(C)=\frac{2\theta_2}{\pi^2}(2+\theta_1), \quad -\frac{2}{\pi^2}\le \tau(C)\leq \frac{2}{\pi^2}.\nonumber
\end{eqnarray}
\end{lemma}

The proof of this lemma is based on the lemma 2 of \cite{Longla4}, taking $k=1$.

Several methods of estimating copulas have been studied in the literature, including the Maximum Likelihood method, the two-stage pseudo-maximum likelihood method and the method of moments. For a review of these methods, see \cite{Joe1}, \cite{Charpentier}, \cite{GenestR}, \cite{Durrleman}, \cite{Abegaz}, \cite{Hofert} and \cite{Njomen1, Njomen2}.

\cite{Joe2} notes that for these aforementioned methods, it is not possible to find analytical solutions. That is why, more often than not, the numerical method is used.\\
More recently, \cite{LonglaMous} have demonstrated that there is another estimator, better than the Maximum Likelihood estimator, which can admit analytical solutions. This paper is also a continuation of the work presented at the conference in \cite{Djongreba1} and is part of the work in our dissertation in \cite{Djongreba2}.

The rest of this paper is structured as follows: In section \ref{c4s2}, considering the copula of interest, the maximum likelihood estimation method is used. Section \ref{c4s3} is devoted to the estimator proposed by \cite{LonglaMous}. A simulation study is carried out to compare the different estimation methods used, as studied in section \ref{c4s5}.

\section{Maximum likelihood estimation(MLE)}
\label{c4s2}

The maximum likelihood method is one of the most widely used methods for statistical estimation in the literature.

For the Markov chain $(U_0, \cdots, U_n)$ generated by the copula \eqref{cop} and considering the uniform marginal distribution, the log-likelihood function is given by :
\begin{eqnarray*}\ell(\Theta)=\sum\limits_{i=1}^n \ln(1 + 2\theta_1\sin(2\pi U_i)\sin(2\pi U_{i-1}) + 2\theta_2\cos(2\pi U_i)\cos(2\pi U_{i-1})),
\end{eqnarray*} 
and the MLE of $\Theta=(\theta_1,\theta_2)$  is given by :
\begin{equation}
\hat{\Theta}^{ML}=\underset{\lvert\theta_1\lvert+\lvert\theta_2\lvert < \frac{1}{2}}{Argmax}\ell(\Theta).
\end{equation}

\cite{Billingsley1961} proved asymptotic likelihood theory for the MLE of Markov chain parameters $(U_0, \cdots, U_n)$ under the following regularity conditions, which we have reformulated in terms of the parameter space :
\begin{enumerate}
\item The Markov chain is ergodic and not necessarily stationary.
\item For $u\in[0,1]$, the set of $v$ for which $c(u,v)>0$ does not depend on $\Theta$. Particularly, the true parameter $\Theta$ to lie in the interior, preferably in a compact subset separated from the boundary.
\item For $1\leq i,j,k\leq s$, where $s$ is the length of the vector $\Theta$,\\
    \[\frac{\partial}{\partial\theta_i}\ln c(u,v),\frac{\partial^2}{\partial\theta_i\theta_j}\ln c(u,v)\text{ and }\frac{\partial^3}{\partial\theta_i\theta_j\theta_k}\ln c(u,v) \] exist and are continuous over the set of all $\Theta$ considered.
\item For $1\leq i,j,k\leq s$, $A'$ an open subset of the support of the vector $\Theta$:\\
$\mathbb{E}_\Theta\left[\left(\frac{\partial}{\partial\theta_i}\ln c(u,v)\right)^2\right]<\infty$ and $\mathbb{E}_\Theta\left[\underset{\Theta\in A'}{\sup}\lvert\frac{\partial^3}{\partial\theta_i\theta_j\theta_k}\ln c(u,v)\lvert\right]<\infty$.
\item  
\begin{equation}
\label{matrixx}
\sigma_{i,j}=\mathbb{E}_\Theta\left[\frac{\partial}{\partial\theta_i}\ln c(u,v)\frac{\partial}{\partial\theta_j}\ln c(u,v)\right]
\end{equation} 
forms a non-singular $I_n$ matrix.
\end{enumerate}
The following result, gives the CLT and confidence interval of the estimators of the copula \eqref{cop}.
\begin{theorem}\label{MLE1}
For any Markov chain generated by the copula \eqref{cop} and of uniform marginal distribution on $[0,1]$, there exists a consistent MLE $\Theta^{ML}$ such that 
\[\sqrt{n}(\Theta^{ML}-\Theta)\to N(\textbf{0}, I_{2}^{-1}(\Theta)),\]
and the confidence interval $(1-\alpha)100\%$ for $\theta_k$ for the copula is
\begin{equation}\label{ci2}
\left({\theta}^{ML}_k-z_{\dfrac{\alpha}{2}}\sqrt{\dfrac{\left[I_2^{-1} ({\Theta}^{ML})\right]_{k,k}}{n}}~,~  {\theta}^{ML}_k+z_{\dfrac{\alpha}{2}}\sqrt{\dfrac{\left[I_2^{-1} ({\Theta}^{ML})\right]_{k,k}}{n}} \right).
\end{equation}
\end{theorem}

We can also estimate the various coefficients using the ergodic theorem.\\
According to the ergodic theorem, if the process $(U_0, \cdots, U_n)$ is a Markov chain, then for any measurable function $f$ such that $\mathbb{E}\vert f(U_0)\vert <+\infty$, we have :
\begin{eqnarray*}
\frac{1}{n} \sum_{i=0}^{n} f(U_i) \longrightarrow \mathbb{E}( f(U_0) \vert I) \quad \text{almost surely, as $n \to +\infty$}.
\end{eqnarray*}

This ergodic theorem establishes the convergence of the arithmetic mean to a $I-$measurable random variable.\\
Let $\varepsilon_i = \left\lbrace (U_{i-1}, U_i)\right\rbrace_{n}^{1} $. We know from \cite{LonglaP2} that $\varepsilon_i$ is a Markov chain because $(U_i, U_{i-1})$ is a Markov chain.\\
Let $f_{1}(u,v)=-\dfrac{4\sin^2(2\pi u)\sin^2(2\pi v)}{c_{\Theta^{ML}}^{2}(u,v)}$.\\
We know from Billingsley's regularity condition 3 that $f_{1}$ is is continuous and therefore measurable, and Billingsley's regularity condition 4 guarantees that
$\displaystyle \mathbb{E}\vert f_{1}(\varepsilon_1) \vert <+\infty$ with $f_{1}(\varepsilon_1)=f_1(U_{0}, U_1)$.\\
Since the conditions of the ergodicity theorem are verified, we can write
\begin{eqnarray*}
\frac{1}{n} \sum_{i=0}^{n} f_{i}(\varepsilon_i) \longrightarrow \mathbb{E}( f_{1}(\varepsilon_1) )=\mathbb{E}( f_1(U_{0}, U_1) )= -\sigma_{1,1}.
\end{eqnarray*}
Thus an estimator of $\sigma_{1,1}$ is given by $\displaystyle \hat{\sigma_{1,1}}=-\frac{1}{n} \sum_{i=0}^{n} f_{i}(\varepsilon_i)$,\\
that is 
$$\displaystyle \hat{\sigma_{1,1}}=\frac{4}{n} \sum_{i=0}^{n}\dfrac{\sin^2(2\pi U_i)\sin^2(2\pi U_{i-1})}{c_{\Theta^{ML}}^{2}(U_{i},U_{i-1})},$$
and similarly for the other cases, we have :
\begin{eqnarray*} \hat{\sigma_{2,2}}=\frac{4}{n} \sum_{i=0}^{n}\dfrac{\cos^2(2\pi U_i)\cos^2(2\pi U_{i-1})}{c_{\Theta^{ML}}^{2}(U_{i},U_{i-1})},
\end{eqnarray*}
\begin{eqnarray*} \hat{\sigma_{1,2}}=\hat{\sigma_{2,1}}=\frac{4}{n} \sum_{i=0}^{n}\dfrac{\sin(2\pi U_i)\cos(2\pi U_i)\sin(2\pi U_{i-1})\cos(2\pi U_{i-1})}{c_{\Theta^{ML}}^{2}(U_{i},U_{i-1})}.
\end{eqnarray*}

Let us end this section with a proposition that follows naturally from the proof of Theorem \ref{MLE1} (regularity condition 5).

\begin{proposition}
\label{p1c4}
The variance-covariance matrix of copula \eqref{cop} with density \eqref{density} is given by : 
\begin{equation}
\label{matrix3}
I_2(\Theta)=
\begin{bmatrix}
\sigma_{1,1} & \sigma_{1,2} \\
\sigma_{2,1} & \sigma_{2,2}
\end{bmatrix} 
\end{equation} 
with
\begin{equation*}
\sigma_{1,1} = 4\sum_{k=0}^{\infty}\sum_{l=0}^{k}(-1)^k C_{k}^{l}2^k\theta_{1}^{l}\theta_{2}^{k-l} \left( A_{k,l}\right)^2,
\end{equation*}

\begin{equation*}
\sigma_{2,2} = 4\sum_{k=0}^{\infty}\sum_{l=0}^{k}(-1)^k C_{k}^{l}2^k\theta_{1}^{l}\theta_{2}^{k-l} \left( B_{k,l}\right)^2 
\end{equation*}
and
\begin{equation*}
\sigma_{1,2} = \sigma_{2,1}=4\sum_{k=0}^{\infty}\sum_{l=0}^{k}(-1)^k C_{k}^{l}2^k\theta_{1}^{l}\theta_{2}^{k-l} \left( C_{k,l}\right)^2 
\end{equation*}
where
{\normalsize
\begin{eqnarray*}
A_{k,l}
&=&
\int_{0}^{1} \sin^{l+2}(2\pi x) \cos^{k-l}(2\pi x)dx\\
&=&
\begin{cases}
\displaystyle (-1)^p\frac{ (-2p+1)(-2p+3)\cdots (2q-2p-3)(2q-2p-1)}{(2p + 1)^{q-1}}
& \text{if\quad $k=2q$ and $l=2p$} \vspace{0.3cm}\\
\displaystyle 0
& \text{otherwise}.
\end{cases}
\end{eqnarray*}
}

{\normalsize
\begin{eqnarray*}
B_{k,l}
&=& 
\int_{0}^{1} \sin^{l}(2\pi x) \cos^{k-l+2}(2\pi x)dx \\
&=&
\begin{cases}
\displaystyle (-1)^{p-1}\frac{ (-2p+3)(-2p+5)\cdots (2q-2p+1)(2q-2p+3)}{(2p - 1)^{q}}
& \text{if\quad $k=2q$ and $l=2p$} \vspace{0.3cm}\\
\displaystyle 0
& \text{otherwise}.
\end{cases}
\end{eqnarray*}
}
and
{\normalsize
\begin{eqnarray*}
C_{k,l}
&=& 
\int_{0}^{1} \sin^{l+1}(2\pi x) \cos^{k-l+1}(2\pi x)dx \\
&=&
\begin{cases}
\displaystyle \frac{ (2q+1)!\Gamma(q)}{2^{p+2}(2q-2)\cdots (2q-2p+4)(2q-2p+2)\sqrt{\pi}\Gamma(q+\frac{5}{2})}
& \text{if\quad $k=2q+1$ and $l=2p+1$} \vspace{0.3cm}\\
\displaystyle 0
& \text{otherwise}.
\end{cases}
\end{eqnarray*}
}
\end{proposition}

\section{The new Approach of \cite{LonglaMous}}
\label{c4s3}

Let the Markov chain $(U_0,\cdots, U_n)$ be generated using the copula of the form \eqref{cop}.\\
According to \cite{LonglaMous}, the estimator of $\theta_k$ is given by :
\begin{eqnarray*}
\label{1}
\hat{\theta}_k=\dfrac{1}{n}\sum\limits_{i=1}^{n}\varphi_k(U_i)\varphi_k(U_{i-1}),
\end{eqnarray*}
Let us recall that it was shown in \cite{Longla4} that for any sequences $\theta_k$ and $\varphi_k(x)$ : 
\begin{itemize}
\item The sequence of $\lvert{}\theta_k\lvert{}$ has a finite number of values or converges to $0$.
\item The set $\{\varphi_k(x), k\in\mathbb{N}\}$ is an orthonormal basis  of $L^2(0,1)$.
\end{itemize} 
Furthermore, as \cite{LonglaMous} point out, this estimator can be interpreted as a generalized method-of-moments estimator. We can expect it to be better than MLE because as the results below show, it admits an explicit form of the variance-covariance matrix and takes less time in the estimation process as indicated in the part reserved for simulation.

In contrast to the Maximum likelihood estimator, we find that Longla and Mous-Abou's new estimation approach explicitly yields estimators of $\Theta$. These estimators are unbiased and their asymptotic variances and covariances have a closed form. This is justified by Theorem 3.1 of \cite{LonglaMous}, which states that :
\begin{theorem} \label{lambda1}
For any copula-based Markov chain $(U_0,U_1, \cdots, U_n)$ generated by the copula \eqref{copt} and the uniform marginal distribution, $\hat{\theta}_k$ is an unbiased consistent estimator of $\theta_k$ provided that
$$\sum_{z=1}^{\infty} \lvert{}\theta_z\lvert{} \left( \int_0^1\varphi_z(x)\varphi_k^2(x)dx\right)^2< \infty.$$
Moreover,    $\sqrt{n}(\hat{\theta}_k-\theta_k)\to N(0,\sigma^2_k)$, where the positve real number $\sigma^2$ is given by  
$$\sigma^2_k=1+\sum_{z=1}^{\infty} \theta_z \left( \int_0^1\varphi_z(x)\varphi_k^2(x)dx\right) ^2+\lambda_k^2\left(2\int_0^1\varphi^4_k(x)dx-3\right) +2\sum_{z=1}^{\infty}\frac{\theta_k^2\theta_z}{1-\theta_z}\left( \int_0^1\varphi_z(x)\varphi_k^2(x)dx\right)^2.$$
\end{theorem}

This allows us to write
\begin{eqnarray*}
\label{1}
\hat{\theta}_1=\dfrac{1}{n}\sum\limits_{i=1}^{n}\varphi_1(U_i)\varphi_1(U_{i-1}) &,& \hat{\theta}_2=\dfrac{1}{n}\sum\limits_{i=1}^{n}\varphi_2(U_i)\varphi_2(U_{i-1}),
\end{eqnarray*}
where $\varphi_1(U)=\sqrt{2}\sin(2\pi U) \quad \text{et} \quad \varphi_2(U)=\sqrt{2}\cos(2\pi U)$.

Now $\hat{\Theta}=(\hat{\theta}_1,\hat{\theta}_2)$ satisfies
$
\sqrt{n}(\hat{\Theta}-\Theta)\longrightarrow {N}\left(\textbf{0}, \Sigma\right),$ where $\Sigma$ is the 
variance-covariance matrix defined in Proposition \ref{components} below, which builds on Proposition 4.1 of \cite{LonglaMous}.

\begin{proposition}\label{components} The copula \eqref{cop} is constructed using uniformly bounded functions $\varphi_k(x)$ and the sum of absolute values of parameters is bounded. 
For the copula \eqref{cop} with density \eqref{density} and $\hat{\theta}=(\hat{\theta}_1,\hat{\theta}_2)$, we have :

\begin{equation}
 \label{matrix2}
   \Sigma=\left(\begin{matrix}
    1+\dfrac{\theta_{2}}{2}+\dfrac{\theta_1^2\theta_{2}}{1-\theta_{2}}&~~ \theta_1\left(\dfrac{1}{2}-\theta_2\right)\\~\\
    \theta_1\left(\dfrac{1}{2}-\theta_2\right)&~~ 1
    \end{matrix}\right).
\end{equation}

\end{proposition}

\cite{LonglaMous} note that obtaining this matrix enables us to construct confidence intervals for each of the copula's parameters. Any hypothesis test on these parameters can use the multivariate central limit theorem obtained.
\begin{remark}\label{rmk1}
Under the assumptions of Proposition \ref{components}, the individual confidence interval for each of the parameters is given by :
\begin{equation}
\label{ci1} 
\left(\hat{\theta}_k-z_{\frac{\alpha}{2}}\frac{\hat{\sigma}_k}{\sqrt{n}},\quad  \hat{\theta}_k+z_{\frac{\alpha}{2}}\frac{\hat{\sigma}_k}{\sqrt{n}}\right).
\end{equation} 
\[ \text{Moreover,}\quad  Q=n(\hat{\Theta}-\Theta)'\Sigma^{-1}(\hat{\Theta}-\Theta)\underset{n\rightarrow \infty}{\longrightarrow} \chi^2_2, \quad \text{and}\] 
\begin{eqnarray}C=\left\{\Theta\in\mathbb{R}^2: \hat{Q}< \chi^2_\alpha(2) \right\}
=\left\{\Theta\in\mathbb{R}^2: n(\hat{\Theta}-\Theta)'\hat{\Sigma}^{-1}(\hat{\Theta}-\Theta)< \chi_\alpha^2(2),\right\}
\end{eqnarray}
is the $(1-\alpha)100\%$ confidence region for the vector $\Theta$,
$\chi^2_{\alpha}(2)$ is given by $P(\chi^2(2)>\chi^2_\alpha(2))=\alpha$,  
$\hat{\sigma}_k$ ($\hat{\tau}_k$) is the estimate of $\sigma_k$ ($\tau_k$)obtained by 
replacing $\theta_k$ by their estimates in the matrix $\Sigma$.
\end{remark}

\section{Simulation study and comparison of different methods}
\label{c4s5}

In this section, we carry out a simulation study to compare the different results obtained in the previous section. Note, however, that we have not included the 2SPMLE method in this comparison, which will certainly be the subject of subsequent.\\
For this simulation, we generate sample sizes $n$ of different types. The main element we use for comparison is the execution time of the different estimation methods. We equally use the MSE (Mean Squared Error).

It has been shown in \cite{Darsow} that the transition kernel for a copula-based Markov chain is given by the derivative with respect to the first variable of the copula by $P(x, [0,y])=C_{,1}(x,y)$. Therefore, we use the following algorithm to generate the random variable.
\textit{ \begin{enumerate}
\item Generate $U_0 \sim Unif(0,1)$;
\item Take $U[1]=U_0$;\\
For $2\leq i\leq n+1$: 
\item Generate $w\sim Unif(0,1)$;
\item $U[i]$ is the unique root on $[0,1]$ of the equation $ C_{,1}(U[i-1],U[i])-w=0$. 
\end{enumerate} }
The implementation of this algorithm in the software \textbf{R} is done as in the \textbf{R} code in the appendix, where we consider different sample sizes to better see the dependency between the generated data. The result of this variable generation is shown in figure \ref{Fig1c4} as follows :
\begin{figure}[H]
\centering
\begin{subfigure}[b]{0.4\linewidth}
\includegraphics[width=\linewidth]{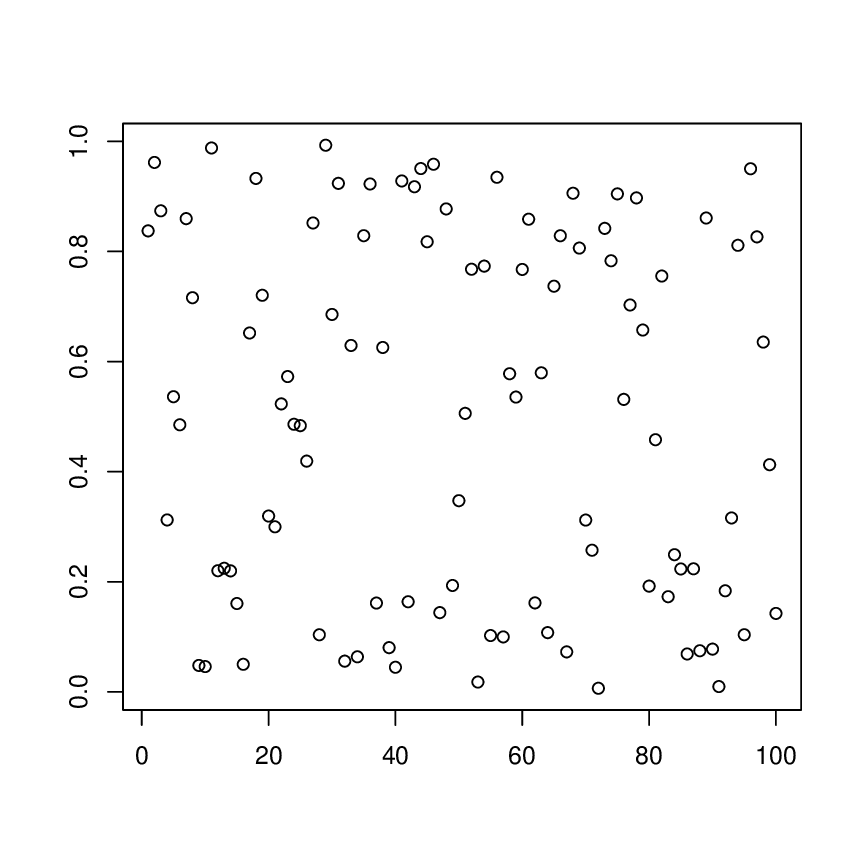}
\caption{ $n=100$} \label{Fig02c4a}
\end{subfigure}
\begin{subfigure}[b]{0.4\linewidth}
\includegraphics[width=\linewidth]{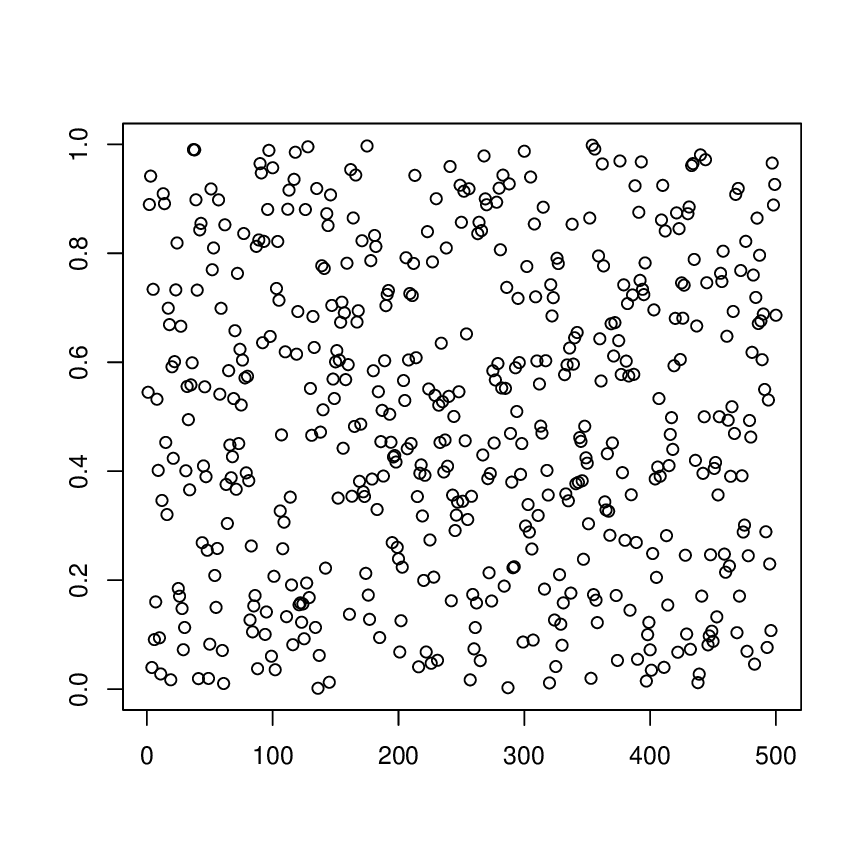}
\caption{ $n=500$} \label{Fig1c4b}
\end{subfigure}
\begin{subfigure}[b]{0.4\linewidth}
\includegraphics[width=\linewidth]{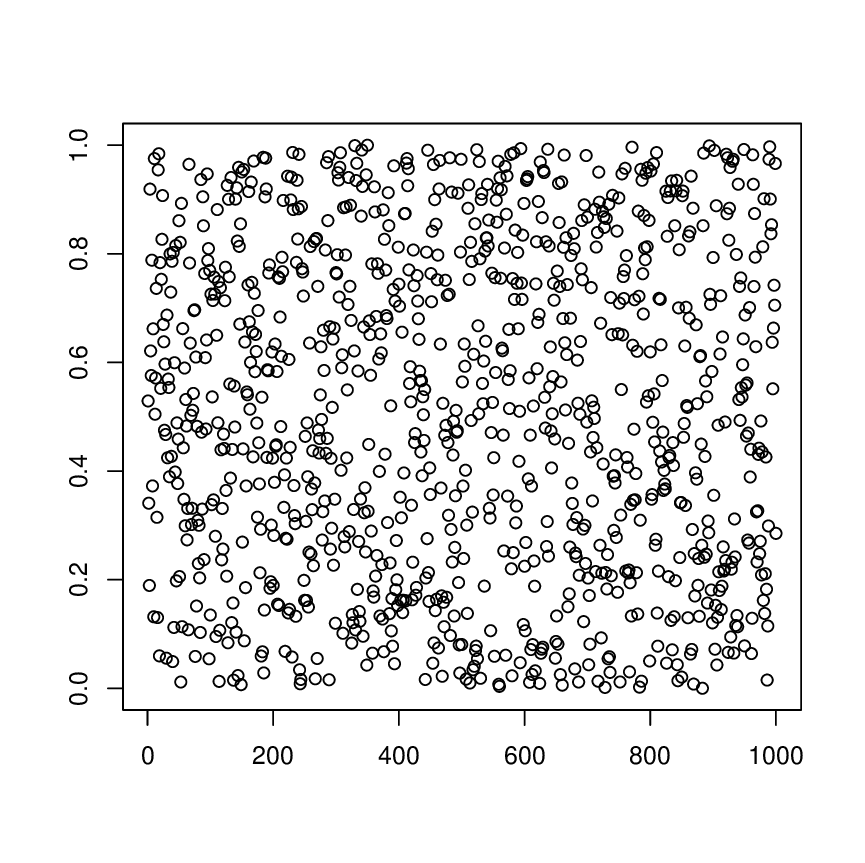}
\caption{ $n=1000$} \label{Fig1c4c}
\end{subfigure}
\begin{subfigure}[b]{0.4\linewidth}
\includegraphics[width=\linewidth]{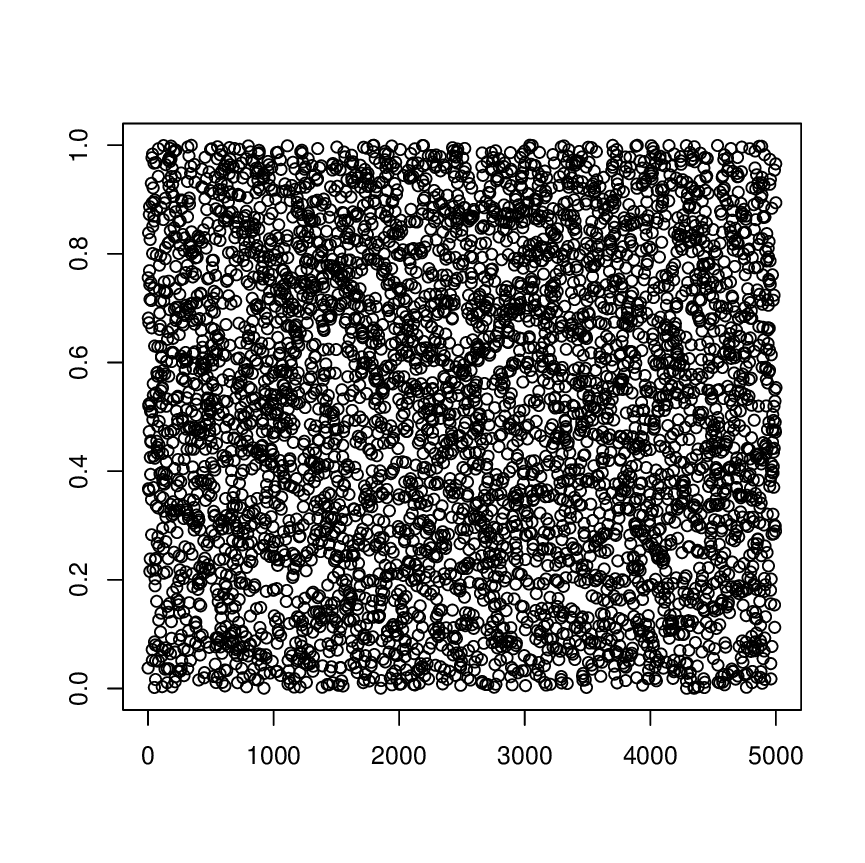}
\caption{ $n=5000$} \label{Fig1c4d}
\end{subfigure}
\caption{Data generated under the copula $C(u,v)$ for samples of size $n$, with $\theta_1=0.01$ and $\theta_2=0.03$. }
\label{Fig1c4}
\end{figure}
Figure \ref{Fig1c4} clearly shows that larger samples provide a clearer visual representation of the dependence structure implied by the fixed copula parameters.\\
The following notations and formulas have been used in the various tables that follow:
\begin{itemize}
\item MLE= Maximum Likelihood Estimate;
\item LME= Longla and Mous-Abou Estimate;
\item CI= Confidence Interval;
\item CP= Coverage Probability;
\item MC sd= Monte Carlo standard errors;
\item CT= Computation Time;
\item $\displaystyle Bias=\hat{\Theta_i}-\Theta_i,$ where $\hat{\Theta_i}$ is the estimator of $\Theta_i$;
\item $\displaystyle MSE=\frac{1}{500}\sum_{i=1}^{500}(\hat{\Theta_i}-\Theta_i)^2$, where $500$ is the number of replications.
\end{itemize}

We obtain the following results \\
For each given sample size, a data set has been simulated, representing a Markov chain generated by the copula $C(u,v)$ and the uniform marginal distribution.\\
After running each of these simulations $500$ times, we counted the number of intervals including the true value of the parameter to obtain the coverage probability, which should represent $95$ out of the $100$ of intervals constructed per case. We also calculated the average length of the confidence interval. The conclusions of the simulation study are given in the note below.\\
We have considered a more structured design covering in these simulations :
\begin{itemize}
\item Weak, moderate, and strong dependence;
\item Positive and negative values of $\theta_1$ and $\theta_2$;
\item cases where only one parameter is nonzero;
\item Points near the boundary of the parameter space;
\item smaller sample sizes.
\end{itemize}
\begin{sidewaystable}
\caption{Comparison of MLE and LME estimates, bias, MSEs and MC sd  for $\theta_1=0$ and $\theta_2=0.3$.}
\label{tab1}
\begin{tabular*}{\textheight}{@{\extracolsep\fill}lccccccccc}
\toprule
& & \multicolumn{2}{c}{Estimates} & \multicolumn{2}{c}{Bias} & \multicolumn{2}{c}{MSEs} & \multicolumn{2}{c}{MC Sd}\\ 
\cmidrule(lr){3-4} \cmidrule(lr){5-6} \cmidrule(lr){7-8} \cmidrule(lr){9-10}
Sample size & Parameter values & MLE & LME & MLE & LME & MLE & LME & MLE & LME \\
\midrule
\multirow{2}{*}{100}  & $\theta_1 = 0$ & 0.01183  & 0.01390  & 0.01183  & 0.01390 & 0.00869 & 0.01043 & 0.09330 & 0.10216 \\
                    & $\theta_2 = 0.3$ & 0.19711  & 0.17800  & -0.10289 & -0.12200  & 0.00815 & 0.01029 & 0.09041 & 0.10154 \\
\noalign{\smallskip} 
\multirow{2}{*}{500}  & $\theta_1 = 0$ & -0.00567 & -0.01050 & -0.00567 & -0.01050  & 0.00179 & 0.00181 & 0.04235 & 0.04252 \\
                    & $\theta_2 = 0.3$ & 0.30239  & 0.28563  & 0.00239  & -0.01437  & 0.00165 & 0.00196 & 0.04068 & 0.04411 \\
\noalign{\smallskip}
\multirow{2}{*}{1000} & $\theta_1 = 0$ & 0.03016  & 0.02698  & 0.03016  & 0.02698 & 0.00097 & 0.00099 & 0.03132 & 0.03143 \\
                    & $\theta_2 = 0.3$ & 0.30934  & 0.29144  & 0.00934 & -0.00856 & 0.00082 & 0.00104 & 0.02874 & 0.03224 \\
\noalign{\smallskip}
\multirow{2}{*}{5000} & $\theta_1 = 0$ & -0.01865 & -0.01710 & -0.01865 & -0.01710 & 0.00020 & 0.00021 & 0.01443 & 0.01467 \\
                    & $\theta_2 = 0.3$ & 0.30841  & 0.31118  & 0.00841  & 0.01118 & 0.00016 & 0.00019 & 0.01272 & 0.01381 \\
\bottomrule
\end{tabular*}
\vspace*{1cm}
\caption{CI, CP and Time of MLE and LME estimates for $\theta_1=0$ and $\theta_2=0.3$.}
\label{tab2}
\begin{tabular*}{\textheight}{@{\extracolsep\fill}lccccccc}
\toprule
& & \multicolumn{2}{c}{CI} & \multicolumn{2}{c}{CP} & \multicolumn{2}{c}{CT}\\ 
\cmidrule(lr){3-4} \cmidrule(lr){5-6} \cmidrule(lr){7-8}
Sample size & Parameter values & MLE & LME & MLE & LME & MLE & LME\\
\midrule
\multirow{2}{*}{100} & $\theta_1 = 0$ & [-0.17416 ; 0.19782] & [-0.17240 ; 0.20020] & 96.4 & 92.2 & \multirow{2}{*}{00:01:50} & \multirow{2}{*}{00:00:44}\\
                   & $\theta_2 = 0.3$ & [0.00060 ; 0.39363]  & [-0.02226 ; 0.37826] & 97   & 89.2 \\
\noalign{\smallskip}
\multirow{2}{*}{500} & $\theta_1 = 0$ & [-0.09132 ; 0.07997] & [-0.09631 ; 0.07531] & 94.4 & 94 & \multirow{2}{*}{00:06:36} & \multirow{2}{*}{00:03:06}\\
                   & $\theta_2 = 0.3$ & [0.22351 ; 0.38128]  & [0.20419 ; 0.36707]  & 95.6 & 93.6 \\
\noalign{\smallskip}
\multirow{2}{*}{1000}& $\theta_1 = 0$ & [-0.03087 ; 0.09120] & [-0.03428 ; 0.08824] & 95.2 & 95.6 & \multirow{2}{*}{00:13:03} & \multirow{2}{*}{00:06:02}\\
                   & $\theta_2 = 0.3$ & [0.25323 ; 0.36545]  & [0.23339 ; 0.34949]  & 94.8 & 91.4 \\
\noalign{\smallskip}
\multirow{2}{*}{5000}& $\theta_1 = 0$ & [-0.04601 ; 0.00870] & [-0.04445 ; 0.01024] & 96.4 & 96 & \multirow{2}{*}{01:03:29} & \multirow{2}{*}{00:29:58}\\
                   & $\theta_2 = 0.3$ & [0.28415 ; 0.33267]  & [0.28706 ; 0.33529]  & 94.8 & 93 \\
\bottomrule
\end{tabular*}
\end{sidewaystable}

\begin{sidewaystable}
\caption{Comparison of MLE and LME estimates, bias, MSEs and MC sd  for $\theta_1=0.1$ and $\theta_2=0$.}
\label{tab3}
\begin{tabular*}{\textheight}{@{\extracolsep\fill}lccccccccc}
\toprule
& & \multicolumn{2}{c}{Estimates} & \multicolumn{2}{c}{Bias} & \multicolumn{2}{c}{MSEs} & \multicolumn{2}{c}{MC Sd}\\ 
\cmidrule(lr){3-4} \cmidrule(lr){5-6} \cmidrule(lr){7-8} \cmidrule(lr){9-10}
Sample size & Parameter values & MLE & LME & MLE & LME & MLE & LME & MLE & LME \\
\midrule
\multirow{2}{*}{100} & $\theta_1 = 0.1$ & 0.15611  & 0.17350  & 0.05611  & 0.07350 & 0.01045 & 0.01022 & 0.10222 & 0.10110 \\
                     & $\theta_2 = 0$   & -0.05578 & -0.06044 & -0.05578 & -0.06044 & 0.01072 & 0.01059 & 0.10367 & 0.10301 \\
\noalign{\smallskip} 
\multirow{2}{*}{500} & $\theta_1 = 0.1$ & 0.09088  & 0.09647  & -0.00912   & -0.00353  & 0.00191 & 0.00190 & 0.04376 & 0.04363 \\
                       & $\theta_2 = 0$ & 0.00788  & 0.00547  & 0.00788  & 0.00547  & 0.00199 & 0.00202 & 0.04459 & 0.04484 \\
\noalign{\smallskip}
\multirow{2}{*}{1000}& $\theta_1 = 0.1$ & 0.12538  & 0.12502  & 0.02538  & 0.02502 & 0.00101 & 0.00103 & 0.03184 & 0.03209 \\
                       & $\theta_2 = 0$ & 0.01031  & 0.00760  & 0.01031  & 0.00760 & 0.00099 & 0.00100 & 0.03148 & 0.03164 \\
\noalign{\smallskip}
\multirow{2}{*}{5000}& $\theta_1 = 0.1$ & 0.08722  & 0.08574  & -0.01278  & -0.01426  & 0.00020 & 0.00201 & 0.01445 & 0.04488 \\
                       & $\theta_2 = 0$ & 0.01381  & 0.01348  & 0.01381  & 0.01348  & 0.00019 & 0.00186 & 0.01380 & 0.04293 \\
\bottomrule
\end{tabular*}

\vspace*{1cm}
\caption{CI, CP and Time of MLE and LME estimates for $\theta_1=0.1$ and $\theta_2=0$.}
\label{tab4}
\begin{tabular*}{\textheight}{@{\extracolsep\fill}lccccccc}
\toprule
& & \multicolumn{2}{c}{CI} & \multicolumn{2}{c}{CP} & \multicolumn{2}{c}{CT}\\ 
\cmidrule(lr){3-4} \cmidrule(lr){5-6} \cmidrule(lr){7-8}
Sample size & Parameter values & MLE & LME & MLE & LME & MLE & LME\\
\midrule
\multirow{2}{*}{100} & $\theta_1 = 0.1$ & [-0.02743 ; 0.33965] & [-0.00733 ; 0.35433] & 93.2 & 91.8 & \multirow{2}{*}{00:01:44} & \multirow{2}{*}{00:00:44}\\
                       & $\theta_2 = 0$ & [-0.25936 ; 0.14780] & [-0.26340 ; 0.14251] & 96   & 95.6 \\
\noalign{\smallskip}
\multirow{2}{*}{500} & $\theta_1 = 0.1$ & [0.00657 ; 0.17519]  & [0.01237 ; 0.18056]  & 95.8 & 94.6 & \multirow{2}{*}{00:06:14} & \multirow{2}{*}{00:02:59}\\
                       & $\theta_2 = 0$ & [-0.08297 ; 0.09873] & [-0.08538 ; 0.09632] & 94.2 & 94.2 \\
\noalign{\smallskip}
\multirow{2}{*}{1000}& $\theta_1 = 0.1$ & [0.06449 ; 0.18627]  & [0.06412 ; 0.18592]  & 95   & 94.2 & \multirow{2}{*}{00:12:13} & \multirow{2}{*}{00:05:46}\\
                       & $\theta_2 = 0$ & [-0.05247 ; 0.07311] & [-0.05521 ; 0.07040] & 94.4 & 93 \\
\noalign{\smallskip}
\multirow{2}{*}{5000}& $\theta_1 = 0.1$ & [0.05950 ; 0.11495]  & [0.05800 ; 0.11348]  & 95.6 & 95.4 & \multirow{2}{*}{01:00:42} & \multirow{2}{*}{00:15:38}\\
                       & $\theta_2 = 0$ & [-0.01373 ; 0.04137] & [-0.01408 ; 0.04104] & 95.2 & 95.2 \\
\bottomrule
\end{tabular*}
\end{sidewaystable}

\begin{sidewaystable}
\caption{Comparison of MLE and LME estimates, bias, MSEs and MC sd  for $\theta_1=0.1$ and $\theta_2=-0.3$.}
\label{tab5}
\begin{tabular*}{\textheight}{@{\extracolsep\fill}lccccccccc}
\toprule
& & \multicolumn{2}{c}{Estimates} & \multicolumn{2}{c}{Bias} & \multicolumn{2}{c}{MSEs} & \multicolumn{2}{c}{MC Sd}\\ 
\cmidrule(lr){3-4} \cmidrule(lr){5-6} \cmidrule(lr){7-8} \cmidrule(lr){9-10}
Sample size & Parameter values & MLE & LME & MLE & LME & MLE & LME & MLE & LME \\
\midrule
\multirow{2}{*}{100} & $\theta_1 = 0.1$ & 0.08961  & 0.14419  & -0.01039 & 0.04419 & 0.00832 & 0.01011 & 0.08976 & 0.10053 \\
                    & $\theta_2 = -0.3$ & -0.34323 & -0.32451 & -0.04323 & -0.02451 & 0.00810 & 0.01143 & 0.08989 & 0.10701 \\
\noalign{\smallskip} 
\multirow{2}{*}{500} & $\theta_1 = 0.1$ & 0.06610  & 0.08354  & -0.03390  & -0.01646  & 0.00184 & 0.00195 & 0.04287 & 0.04414 \\
                    & $\theta_2 = -0.3$ & -0.28712 & -0.27173 & 0.01288  & 0.02827   & 0.00156 & 0.00202 & 0.03947 & 0.04495 \\
\noalign{\smallskip}
\multirow{2}{*}{1000}& $\theta_1 = 0.1$ & 0.09134  & 0.10652  & -0.00866 & 0.00652 & 0.00100 & 0.00104 & 0.03176 & 0.03229 \\
                    & $\theta_2 = -0.3$ & -0.25906 & -0.26566 &  0.04094 & 0.03434 & 0.00076 & 0.00097 & 0.02774 & 0.03111 \\
\noalign{\smallskip}
\multirow{2}{*}{5000}& $\theta_1 = 0.1$ & 0.07764  & 0.08016  & -0.02236 & -0.01984 & 0.00021 & 0.00022 & 0.01452 & 0.01475 \\
                    & $\theta_2 = -0.3$ & -0.28135 & -0.27948 &  0.01865 &  0.02052  & 0.00015 & 0.00019 & 0.01264 & 0.01385 \\
\bottomrule
\end{tabular*}

\vspace*{1cm}
\caption{CI, CP and Time of MLE and LME estimates for $\theta_1=0.1$ and $\theta_2=-0.3$.}
\label{tab6}
\begin{tabular*}{\textheight}{@{\extracolsep\fill}lccccccc}
\toprule
& & \multicolumn{2}{c}{CI} & \multicolumn{2}{c}{CP} & \multicolumn{2}{c}{CT}\\ 
\cmidrule(lr){3-4} \cmidrule(lr){5-6} \cmidrule(lr){7-8}
Sample size & Parameter values & MLE & LME & MLE & LME & MLE & LME\\
\midrule
\multirow{2}{*}{100} & $\theta_1 = 0.1$ & [-0.08972 ; 0.26896]  & [-0.03020 ; 0.31858]  & 95.6 & 92.2 & \multirow{2}{*}{00:01:54} & \multirow{2}{*}{00:00:43}\\
                    & $\theta_2 = -0.3$ & [-0.51881 ; -0.16765] & [-0.50591 ; -0.14311] & 97   & 89 \\
\noalign{\smallskip}
\multirow{2}{*}{500} & $\theta_1 = 0.1$ & [-0.01457 ; 0.14679]  & [0.00316 ; 0.16392]   & 96.6 & 95 & \multirow{2}{*}{00:06:16} & \multirow{2}{*}{00:03:06}\\
                    & $\theta_2 = -0.3$ & [-0.36905 ; -0.20519] & [-0.35558 ; -0.18787] & 92.8 & 89.6 \\
\noalign{\smallskip}
\multirow{2}{*}{1000}& $\theta_1 = 0.1$ & [0.03208 ; 0.15061]   & [0.04775 ; 0.16530]   & 96   & 94.2 & \multirow{2}{*}{00:13:02} & \multirow{2}{*}{00:06:04}\\
                    & $\theta_2 = -0.3$ & [-0.31536 ; -0.20275] & [-0.32127 ; -0.21004] & 93.6 & 91.4 \\
\noalign{\smallskip}
\multirow{2}{*}{5000}& $\theta_1 = 0.1$ & [0.05056 ; 0.10472]   & [0.05309 ; 0.10723]   & 95.8 & 96 & \multirow{2}{*}{01:03:10} & \multirow{2}{*}{00:29:53}\\
                    & $\theta_2 = -0.3$ & [-0.30644 ; -0.25626] & [-0.30465 ; -0.25431] & 94.6 & 90.2 \\
\bottomrule
\end{tabular*}
\end{sidewaystable}

\begin{sidewaystable}
\caption{Comparison of MLE and LME estimates, bias, MSEs and MC sd  for $\theta_1=-0.1$ and $\theta_2=0.3$.}
\label{tab7}
\begin{tabular*}{\textheight}{@{\extracolsep\fill}lccccccccc}
\toprule
& & \multicolumn{2}{c}{Estimates} & \multicolumn{2}{c}{Bias} & \multicolumn{2}{c}{MSEs} & \multicolumn{2}{c}{MC Sd}\\ 
\cmidrule(lr){3-4} \cmidrule(lr){5-6} \cmidrule(lr){7-8} \cmidrule(lr){9-10}
Sample size & Parameter values & MLE & LME & MLE & LME & MLE & LME & MLE & LME \\
\midrule
\multirow{2}{*}{100}  & $\theta_1 =-0.1$ & -0.10930 & -0.12500 & -0.00930 & -0.02500 & 0.00803 & 0.01055 & 0.08944 & 0.10274 \\
                      & $\theta_2 = 0.3$ & 0.17424  & 0.16295  & -0.12576 & -0.13705 & 0.00761 & 0.01041 & 0.08714 & 0.10211 \\
\noalign{\smallskip} 
\multirow{2}{*}{500}  & $\theta_1 =-0.1$ & -0.11167 & -0.12314 & -0.01167 & -0.02314 & 0.00163 & 0.00193 & 0.04049 & 0.04199 \\
                      & $\theta_2 = 0.3$ & 0.27944  & 0.26779  & -0.02056 & -0.03221 & 0.00160 & 0.04378 & 0.04004 & 0.04384 \\
\noalign{\smallskip}
\multirow{2}{*}{1000} & $\theta_1 =-0.1$ & -0.07722 & -0.08223 &  0.02278 &  0.01777 & 0.00089 & 0.00091 & 0.02987 & 0.03024 \\
                      & $\theta_2 = 0.3$ & 0.29779  & 0.28696  & -0.00221 & -0.01304 & 0.00081 & 0.00106 & 0.02862 & 0.03259 \\
\noalign{\smallskip}
\multirow{2}{*}{5000} & $\theta_1 =-0.1$ & -0.11581 & -0.11804 & -0.01581 & -0.01804 & 0.00020 & 0.00022 & 0.01445 & 0.01486 \\
                      & $\theta_2 = 0.3$ & 0.31138  & 0.31275  & 0.01138  & 0.01275 & 0.00016 & 0.00019 & 0.01250 & 0.01379 \\
\bottomrule
\end{tabular*}

\vspace*{1cm}
\caption{CI, CP and Time of MLE and LME estimates for $\theta_1=-0.1$ and $\theta_2=0.3$.}
\label{tab8}
\begin{tabular*}{\textheight}{@{\extracolsep\fill}lccccccc}
\toprule
& & \multicolumn{2}{c}{CI} & \multicolumn{2}{c}{CP} & \multicolumn{2}{c}{CT}\\ 
\cmidrule(lr){3-4} \cmidrule(lr){5-6} \cmidrule(lr){7-8}
Sample size & Parameter values & MLE & LME & MLE & LME & MLE & LME\\
\midrule
\multirow{2}{*}{100} & $\theta_1 =-0.1$ & [-0.28633 ; 0.06772]  & [-0.30029 ; 0.05029]  & 96   & 91.6 & \multirow{2}{*}{00:01:53} & \multirow{2}{*}{00:00:43}\\
                     & $\theta_2 = 0.3$ & [-0.01720 ; 0.36569]  & [-0.03058 ; 0.35647]  & 96.4 & 88.2 \\
\noalign{\smallskip}
\multirow{2}{*}{500} & $\theta_1 =-0.1$ & [-0.19486 ; -0.02848] & [-0.20595 ; -0.04033] & 94.4 & 93.6 & \multirow{2}{*}{00:06:38} & \multirow{2}{*}{00:03:02}\\
                     & $\theta_2 = 0.3$ & [0.19939 ; 0.35950]   & [0.18620 ; 0.34938]   & 96   & 92.6 \\
\noalign{\smallskip}
\multirow{2}{*}{1000}& $\theta_1 =-0.1$ & [-0.13805 ; -0.01640] & [-0.14307 ; -0.02139] & 95   & 94.8 & \multirow{2}{*}{00:12:56} & \multirow{2}{*}{00:05:59}\\
                     & $\theta_2 = 0.3$ & [0.24159 ; 0.35398]   & [0.22967 ; 0.34425]   & 94.8 & 92.6 \\
\noalign{\smallskip}
\multirow{2}{*}{5000}& $\theta_1 =-0.1$ & [-0.14252 ; -0.08909] & [-0.14471 ; -0.09136] & 95.6 & 96.4 & \multirow{2}{*}{01:02:56} & \multirow{2}{*}{00:29:25}\\
                    & $\theta_2 = -0.3$ & [0.28715 ; 0.33562]   & [0.28860 ; 0.33691]   & 95.8 & 92.6 \\
\bottomrule
\end{tabular*}
\end{sidewaystable}

\begin{sidewaystable}
\caption{Comparison of MLE and LME estimates, bias, MSEs and MC sd  for $\theta_1=-0.1$ and $\theta_2=-0.3$.}
\label{tab9}
\begin{tabular*}{\textheight}{@{\extracolsep\fill}lccccccccc}
\toprule
& & \multicolumn{2}{c}{Estimates} & \multicolumn{2}{c}{Bias} & \multicolumn{2}{c}{MSEs} & \multicolumn{2}{c}{MC Sd}\\ 
\cmidrule(lr){3-4} \cmidrule(lr){5-6} \cmidrule(lr){7-8} \cmidrule(lr){9-10}
Sample size & Parameter values & MLE & LME & MLE & LME & MLE & LME & MLE & LME \\
\midrule
\multirow{2}{*}{100}  & $\theta_1 = -0.1$ & -0.10648 & -0.12193 &  0.00648 &  0.02193 & 0.00849 & 0.01042 & 0.09214 & 0.10209 \\
                      & $\theta_2 = -0.3$ & -0.37025 & -0.32063 &  0.07025 &  0.02063 & 0.00826 & 0.01173 & 0.09082 & 0.10842 \\
\noalign{\smallskip} 
\multirow{2}{*}{500}  & $\theta_1 = -0.1$ & -0.10480 & -0.11436 &  0.00480 &  0.01436 & 0.00183 & 0.00191 & 0.04264 & 0.04366 \\
                      & $\theta_2 = -0.3$ & -0.33531 & -0.31451 &  0.03531 &  0.01451 & 0.00155 & 0.00206 & 0.03938 & 0.04533 \\
\noalign{\smallskip}
\multirow{2}{*}{1000} & $\theta_1 = -0.1$ & -0.09993 & -0.09428 &  0.00007 &  0.00572 & 0.00084 & 0.00089 & 0.02903 & 0.02979 \\
                      & $\theta_2 = -0.3$ & -0.28343 & -0.28767 &  0.01657 &  0.01233 & 0.00078 & 0.00100 & 0.02795 & 0.03163 \\
\noalign{\smallskip}
\multirow{2}{*}{5000} & $\theta_1 = -0.1$ & -0.12256 & -0.12240 &  0.02256 &  0.02240 & 0.00020 & 0.00022 & 0.01446 & 0.01477 \\
                      & $\theta_2 = -0.3$ & -0.28703 & -0.27941 &  0.01297 &  0.02059 & 0.00015 & 0.00019 & 0.01231 & 0.01373 \\
\bottomrule
\end{tabular*}

\vspace*{1cm}
\caption{CI, CP and Time of MLE and LME estimates for $\theta_1=-0.1$ and $\theta_2=-0.3$.}
\label{tab10}
\begin{tabular*}{\textheight}{@{\extracolsep\fill}lccccccc}
\toprule
& & \multicolumn{2}{c}{CI} & \multicolumn{2}{c}{CP} & \multicolumn{2}{c}{CT}\\ 
\cmidrule(lr){3-4} \cmidrule(lr){5-6} \cmidrule(lr){7-8}
Sample size & Parameter values & MLE & LME & MLE & LME & MLE & LME\\
\midrule
\multirow{2}{*}{100} & $\theta_1 = -0.1$ & [-0.28059 ; 0.06761]  & [-0.29617 ; 0.05231]  & 97.4 & 92.4 & \multirow{2}{*}{00:01:55} & \multirow{2}{*}{00:00:44}\\
                     & $\theta_2 = -0.3$ & [-0.54284 ; -0.19765] & [-0.51769 ; -0.12357] & 94.8 & 86.2 \\
\noalign{\smallskip}
\multirow{2}{*}{500} & $\theta_1 = -01$  & [-0.18549 ; -0.02410] & [-0.19490 ; -0.03383] & 96   & 95 & \multirow{2}{*}{00:06:44} & \multirow{2}{*}{00:03:01}\\
                     & $\theta_2 = -0.3$ & [-0.41105 ; -0.25956] & [-0.39430 ; -0.23471] & 92.4 & 87.2 \\
\noalign{\smallskip}
\multirow{2}{*}{1000}& $\theta_1 = -0.1$ & [-0.15986 ; -0.03999] & [-0.15433 ; -0.03423] & 95   & 94.4 & \multirow{2}{*}{00:13:07} & \multirow{2}{*}{00:06:01}\\
                     & $\theta_2 = -0.3$ & [-0.33782 ; -0.22903] & [-0.34162 ; -0.23372] & 94   & 91 \\
\noalign{\smallskip}
\multirow{2}{*}{5000}& $\theta_1 = -0.1$ & [-0.14915 ; -0.09597] & [-0.14903 ; -0.09577] & 94.8 & 94.8 & \multirow{2}{*}{01:05:11} & \multirow{2}{*}{00:29:24}\\
                     & $\theta_2 = -0.3$ & [-0.31206 ; -0.26199] & [-0.30479 ; -0.25403] & 94   & 91.8 \\
\bottomrule
\end{tabular*}
\end{sidewaystable}

\begin{sidewaystable}
\caption{Comparison of MLE and LME estimates, bias, MSEs and MC sd  for $\theta_1=0.04$ and $\theta_2=0.01$.}
\label{tab11}
\begin{tabular*}{\textheight}{@{\extracolsep\fill}lccccccccc}
\toprule
& & \multicolumn{2}{c}{Estimates} & \multicolumn{2}{c}{Bias} & \multicolumn{2}{c}{MSEs} & \multicolumn{2}{c}{MC Sd}\\ 
\cmidrule(lr){3-4} \cmidrule(lr){5-6} \cmidrule(lr){7-8} \cmidrule(lr){9-10}
Sample size & Parameter values & MLE & LME & MLE & LME & MLE & LME & MLE & LME \\
\midrule
\multirow{2}{*}{100}  & $\theta_1 = 0.04$ & 0.07839  & 0.08625  & 0.03839  & 0.04625  & 0.01078 & 0.01043 & 0.10386 & 0.10216 \\
                      & $\theta_2 = 0.01$ & -0.05870 & -0.05757 & -0.06870 & -0.06757 & 0.01092 & 0.01066 & 0.10461 & 0.10336 \\
\noalign{\smallskip} 
\multirow{2}{*}{500}  & $\theta_1 = 0.04$ & 0.02602  & 0.02778  & -0.01398 & -0.01222 & 0.00191 & 0.00188 & 0.04377 & 0.04339 \\
                      & $\theta_2 = 0.01$ & 0.00893  & 0.00784  & -0.00107 & -0.00216 & 0.00201 & 0.00202 & 0.04473 & 0.04481 \\
\noalign{\smallskip}
\multirow{2}{*}{1000} & $\theta_1 = 0.04$ & 0.06074  & 0.06020  & 0.02074  & 0.02020  & 0.00099 & 0.00099 & 0.03160 & 0.03150 \\
                      & $\theta_2 = 0.01$ & 0.01831  & 0.01684  & 0.00831  & 0.00684  & 0.00100 & 0.00101 & 0.03172 & 0.03173 \\
\noalign{\smallskip}
\multirow{2}{*}{5000} & $\theta_1 = 0.04$ & 0.02367  & 0.02344  & -0.01633 & -0.01656 & 0.00021 & 0.00022 & 0.01465 & 0.01471 \\
                      & $\theta_2 = 0.01$ & 0.02391  & 0.02399  & 0.01391  & 0.01399  & 0.00018 & 0.00019 & 0.01376 & 0.01374 \\
\bottomrule
\end{tabular*}

\vspace*{1cm}
\caption{CI, CP and Time of MLE and LME estimates for $\theta_1=0.04$ and $\theta_2=0.01$.}
\label{tab12}
\begin{tabular*}{\textheight}{@{\extracolsep\fill}lccccccc}
\toprule
& & \multicolumn{2}{c}{CI} & \multicolumn{2}{c}{CP} & \multicolumn{2}{c}{CT}\\ 
\cmidrule(lr){3-4} \cmidrule(lr){5-6} \cmidrule(lr){7-8}
Sample size & Parameter values & MLE & LME & MLE & LME & MLE & LME\\
\midrule
\multirow{2}{*}{100} & $\theta_1 = 0.04$ & [-0.11037 ; 0.26716] & [-0.10211 ; 0.27461] & 96.4 & 92.6 & \multirow{2}{*}{00:01:49} & \multirow{2}{*}{00:00:41}\\
                     & $\theta_2 = 0.01$ & [-0.26189 ; 0.14449] & [-0.26068 ; 0.14555] & 96.8 & 95.4 \\
\noalign{\smallskip}
\multirow{2}{*}{500} & $\theta_1 = 0.04$ & [-0.05862 ; 0.11067] & [-0.05684 ; 0.11241] & 95.6 & 95 & \multirow{2}{*}{00:06:25} & \multirow{2}{*}{00:02:51}\\
                     & $\theta_2 = 0.01$ & [-0.08208 ; 0.09995] & [-0.08318 ; 0.09887] & 94   & 94.4 \\
\noalign{\smallskip}
\multirow{2}{*}{1000}& $\theta_1 = 0.04$ & [-0.00112 ; 0.12260] & [-0.00168 ; 0.12207] & 95.8 & 95 & \multirow{2}{*}{00:12:36} & \multirow{2}{*}{00:05:40}\\
                     & $\theta_2 = 0.01$ & [-0.04449 ; 0.08111] & [-0.04597 ; 0.07964] & 95   & 93.4 \\
\noalign{\smallskip}
\multirow{2}{*}{5000}& $\theta_1 = 0.04$ & [-0.00412 ; 0.05148] & [-0.00436 ; 0.05125] & 96.4 & 95.6 & \multirow{2}{*}{01:03:18} & \multirow{2}{*}{00:27:45}\\
                     & $\theta_2 = 0.01$ & [-0.00370 ; 0.05152] & [-0.00363 ; 0.05160] & 95.2 & 95 \\
\bottomrule
\end{tabular*}
\end{sidewaystable}

\begin{sidewaystable}
\caption{Comparison of MLE and LME estimates, bias, MSEs and MC sd  for $\theta_1=0.14$ and $\theta_2=0.35$.}
\label{tab13}
\begin{tabular*}{\textheight}{@{\extracolsep\fill}lccccccccc}
\toprule
& & \multicolumn{2}{c}{Estimates} & \multicolumn{2}{c}{Bias} & \multicolumn{2}{c}{MSEs} & \multicolumn{2}{c}{MC Sd}\\ 
\cmidrule(lr){3-4} \cmidrule(lr){5-6} \cmidrule(lr){7-8} \cmidrule(lr){9-10}
Sample size & Parameter values & MLE & LME & MLE & LME & MLE & LME & MLE & LME \\
\midrule
\multirow{2}{*}{100}  & $\theta_1 = 0.14$ & 0.20584 & 0.24980 & 0.06584  & 0.10980  & 0.00741 & 0.01014 & 0.08091 & 0.10072 \\
                      & $\theta_2 = 0.35$ & 0.29415 & 0.23926 & -0.05585 & -0.11074 & 0.00623 & 0.01001 & 0.07717 & 0.10012 \\
\noalign{\smallskip} 
\multirow{2}{*}{500}  & $\theta_1 = 0.14$ & 0.14418 & 0.16809 & 0.00418  & 0.02809  & 0.00134 & 0.00189 & 0.03589 & 0.04346 \\
                      & $\theta_2 = 0.35$ & 0.35581 & 0.34926 & 0.00581  & -0.00074 & 0.00114 & 0.00196 & 0.03322 & 0.04419 \\
\noalign{\smallskip}
\multirow{2}{*}{1000} & $\theta_1 = 0.14$ & 0.16223 & 0.18521 & 0.02223  & 0.04521  & 0.00069 & 0.01035 & 0.02545 & 0.10178 \\
                      & $\theta_2 = 0.35$ & 0.33776 & 0.32976 & -0.01224 & -0.02024 & 0.00063 & 0.01117 & 0.02464 & 0.10569 \\
\noalign{\smallskip}
\multirow{2}{*}{5000} & $\theta_1 = 0.14$ & 0.13267 & 0.13050 & -0.00733 & -0.00950 & 0.00014 & 0.00021 & 0.01173 & 0.01436 \\
                      & $\theta_2 = 0.35$ & 0.35311 & 0.35807 &  0.00311 &  0.00807 & 0.00012 & 0.00019 & 0.01112 & 0.01391 \\
\bottomrule
\end{tabular*}

\vspace*{1cm}
\caption{CI, CP and Time of MLE and LME estimates for $\theta_1=0.14$ and $\theta_2=0.35$.}
\label{tab14}
\begin{tabular*}{\textheight}{@{\extracolsep\fill}lccccccc}
\toprule
& & \multicolumn{2}{c}{CI} & \multicolumn{2}{c}{CP} & \multicolumn{2}{c}{CT}\\ 
\cmidrule(lr){3-4} \cmidrule(lr){5-6} \cmidrule(lr){7-8}
Sample size & Parameter values & MLE & LME & MLE & LME & MLE & LME\\
\midrule
\multirow{2}{*}{100} & $\theta_1 = 0.14$ & [0.03714 ; 0.37454] & [0.09193 ; 0.40767] & 97.4 & 91.2 & \multirow{2}{*}{00:02:01} & \multirow{2}{*}{00:00:41}\\
                     & $\theta_2 = 0.35$ & [0.09737 ; 0.49092] & [0.02574 ; 0.45279] & 98   & 86.4 \\
\noalign{\smallskip}
\multirow{2}{*}{500} & $\theta_1 = 0.14$ & [0.05863 ; 0.22972] & [0.08409 ; 0.25208] & 96.8 & 93.4 & \multirow{2}{*}{00:07:45} & \multirow{2}{*}{00:03:03}\\
                     & $\theta_2 = 0.35$ & [0.27958 ; 0.43205] & [0.27174 ; 0.42678] & 96.6 & 89.2 \\
\noalign{\smallskip}
\multirow{2}{*}{1000}& $\theta_1 = 0.14$ & [0.10277 ; 0.22170] & [0.12688 ; 0.24353] & 97.6 & 94.4 & \multirow{2}{*}{00:14:09} & \multirow{2}{*}{00:05:32}\\
                     & $\theta_2 = 0.35$ & [0.28270 ; 0.39281] & [0.27374 ; 0.38578] & 97.2 & 88.2 \\
\noalign{\smallskip}
\multirow{2}{*}{5000}& $\theta_1 = 0.14$ & [0.10559 ; 0.15976] & [0.10341 ; 0.15758] & 97.2 & 95 & \multirow{2}{*}{01:12:56} & \multirow{2}{*}{00:28:50}\\
                     & $\theta_2 = 0.35$ & [0.33018 ; 0.37604] & [0.33545 ; 0.38069] & 97.2 & 90.2 \\
\bottomrule
\end{tabular*}
\end{sidewaystable}

\textbf{\underline{Comments on the Tables:}}

The results are summarized as follows :
\begin{enumerate}
\item In Tables \ref{tab1}, \ref{tab3}, \ref{tab5}, \ref{tab7}, \ref{tab9}, \ref{tab11} and \ref{tab13}, estimates are provided for a sample size of $100, 500, 1000$ and $5000$ each.
\item The $R$ function {\it constrOptim} is used to obtain the MLE. This function is initialized to $(0,0)$ for the copula $C(u,v)$ under study. Thanks to the flexibility of the function, we have succeeded in optimizing the likelihood function while maintaining the constraints of linear inequality.
\item The estimator proposed by Longla and Mous-Abou challenges the MLE by demonstrating its effectiveness in providing reliable parameter estimates in situations involving small sample sizes. In addition, it shows an increased level of precision as the sample size increases.
\item A significant advantage of the estimator proposed by Longla and Mous-Abou over the MLE is that the latter requires more computation time(see Tables \ref{tab2}, \ref{tab4}, \ref{tab6}, \ref{tab8}, \ref{tab10}, \ref{tab12} and \ref{tab14}) due to the absence of a closed Fisher information matrix for the MLE and a simple form of the variance for the estimators of Longla and Mous-Abou. Moreover, we have seen in the previous sections proposed that, the method of Longla and Mous-Abou has an explicit expression for both the estimate and the confidence interval, which reduces the computation time and errors of the algorithm.
\item In Tables \ref{tab2}, \ref{tab4}, \ref{tab6}, \ref{tab8}, \ref{tab10}, \ref{tab12} and \ref{tab14}, the MLE coverage probabilities are high for small sample sizes, given the specified significance level. This can be interpreted as a case of over-coverage, indicating that the MLE provides wider intervals than necessary to achieve the desired confidence level. The coverage probability falling below the nominal 95 threshold reveals empirical under-coverage caused by the underestimation of analytical standard errors in finite samples. This behavior is attributable to the estimator's asymmetry and the proximity of the copula's boundary constraints. To address this, increasing the sample size would be appropriate.
\item The simulation results presented in Tables \ref{tab1}, \ref{tab3}, \ref{tab5}, \ref{tab7}, \ref{tab9}, \ref{tab11}, and \ref{tab13} frequently show a lower $MSE$ for the LME compared to the MLE (see the $MSE$ column). We also note that the MLE generates fewer errors than LME (see the Bias column). Monte Carlo standard errors have been added so that the reader can judge whether the differences are real.\\  In Tables \ref{tab2}, \ref{tab4}, \ref{tab6}, \ref{tab8}, \ref{tab10}, \ref{tab12}, and \ref{tab14}, the coverage probabilities are generally good for the MLE compared to the LME.
\item Based on points $1, 2, 3, 4, 5$, and $6$ regarding the comments on these tables, we can draw the following conclusions: -- In terms of computation time, bias, and coverage accuracy, the MLE outperforms the LME; -- However, the $MSE$ indicates that the LME outperforms the MLE.
\end{enumerate}

\section{Concluding remarks}

This paper has been concerned with the study of certain estimators of Markov chains based on copulas. We looked at several methods of estimation, including the maximum likelihood method, which is one of the oldest and still widely used. We have also considered the recent method of \cite{LonglaMous}. This recent method has been shown to be a better estimator than the maximum likelihood estimator in \cite{LonglaMous}, as it takes less time to run the estimation algorithms and also offers explicit forms of the estimator and variance-covariance matrix. In this paper, we confirm this fact using the same elements mentioned above. However, using $MSE$ as a basis for comparison shows that one estimator can be superior to the other under certain conditions, such as the chosen sample size and the initial parameter values.\\
Future work should focus on application to real-world data in finance and economics. Further research should also address the estimation of other special cases of Type I Longla copulas.

\section{Proofs}

\subsection{Proof of Theorem \ref{MLE1} and Proposition \ref{p1c4}}

The proof of these results relies on the verification of Billingsley's \cite{Billingsley1961} regularity conditions: 

\begin{enumerate}
\item Since $\psi$-mixing implies ergodicity, it suffices to show from Theorem 2.2.3 of \cite{LonglaMN} or Theorem 3.1 of \cite{Longla4} that $c^n(u,v)\leq M < 2$ on $[0,1]^2$ for all $n$, where $c^n(u,v)$ is the density of $C^n(u,v)$.\\
We have :\\
\begin{center}
$c^n(u,v)=1+(2\theta_1)^n(\sin 2\pi u)(\sin 2\pi v)+(2\theta_2)^n(\cos 2\pi u)(\cos 2\pi v)$,
\end{center}
now $c^n(u,v)\leq \vert c^n(u,v) \vert$,\\
So 
\begin{eqnarray*}
c^n(u,v) 
& \leq &  
\vert 1 + (2\theta_1)^n(\sin 2\pi u)(\sin 2\pi v) +
(2\theta_2)^n(\cos 2\pi u)(\cos 2\pi v) \vert \\
& \leq &  
\vert 1 + (2\theta_1)^n + (2\theta_2)^n \vert \\
& \leq &  
1+\vert (2\theta_1)^n \vert +\vert (2\theta_2)^n \vert \\
& \leq &  
1+\vert (2\theta_1) \vert ^n +\vert (2\theta_2) \vert ^n.
\end{eqnarray*}
Since $\vert (2\theta_1) \vert ^n, \vert (2\theta_2) \vert ^n \to 0$ as $n \to \infty$, then $c^n(u,v)< 2.$

\item It is sufficient to show here that the density $c(u,v)$ is positive within the parameter space.\\
We know that the parameter space is defined by $\displaystyle \vert \theta_1 \vert + \vert \theta_2 \vert \leq \frac{1}{2}$, this implies the interior of the parameter space defined by $\displaystyle \vert \theta_1 \vert + \vert \theta_2 \vert < \frac{1}{2}$.\\
We have $c(u,v)= 1 + (2\theta_1)(\sin 2\pi u)(\sin 2\pi v) +
(2\theta_2)(\cos 2\pi u)(\cos 2\pi v)$,\\
now, $1 \geq \sin (2\pi u) \geq -1$ \quad and \quad $1 \geq \cos (2\pi u) \geq -1$,\\
In addition 
$
\left\{
\begin{array}{c @{\geq} c}
\displaystyle \vert \theta_1 \vert & \theta_1 \vspace{0.3cm}\\
\displaystyle \vert \theta_2 \vert & \theta_2
\end{array}
\right.
$
\quad ie \quad 
$
\left\{
\begin{array}{c @{\geq} c}
\displaystyle -\theta_1 & -\vert \theta_1 \vert \vspace{0.3cm}\\
\displaystyle -\theta_2 & -\vert \theta_2 \vert
\end{array}
\right.
$\\
So 
\begin{eqnarray*}
c(u,v) 
& \geq &   
1 - 2\theta_1 - 2\theta_2 \\
& \geq &   
1-2(\vert \theta_1 \vert +\vert \theta_2 \vert) \\
& > &   
1-2(\frac{1}{2})=0 \quad \text{because $\vert \theta_1 \vert +\vert \theta_2 \vert < \frac{1}{2}$} \\
c(u,v)  & > &    
0.
\end{eqnarray*}
Which proves that the copula density is positive within the parameter space.

\item For $1\leq i,j,k\leq s$, the partial derivatives :\\
    \[\frac{\partial}{\partial\theta_i}\ln c(u,v),\frac{\partial^2}{\partial\theta_i\theta_j}\ln c(u,v)\text{ and }\frac{\partial^3}{\partial\theta_i\theta_j\theta_k}\ln c(u,v) \] exist, since :
    
\begin{eqnarray*}
\frac{\partial}{\partial\theta_1}\ln c(u,v)
& = &   
\frac{2\sin(2\pi u)\sin(2\pi v)}{c(u,v)};
\\
\frac{\partial}{\partial\theta_2}\ln c(u,v)
& = &   
\frac{2\cos(2\pi u)\cos(2\pi v)}{c(u,v)};
\\
\frac{\partial ^2}{\partial\theta_1^{2}}\ln c(u,v)
& = &   
-\frac{4\sin^2(2\pi u)\sin^2(2\pi v)}{c^2(u,v)};
\\
\frac{\partial ^2}{\partial\theta_2^{2}}\ln c(u,v)
& = &   
-\frac{4\cos^2(2\pi u)\cos^2(2\pi v)}{c^2(u,v)};
\\
\frac{\partial ^2}{\partial\theta_1\partial\theta_2}\ln c(u,v)
& = &   
-\frac{4\sin(2\pi u)\sin(2\pi v)\cos(2\pi u)\cos(2\pi v)}{c^2(u,v)}= \frac{\partial ^2}{\partial\theta_2\partial\theta_1}\ln c(u,v);
\\
\frac{\partial ^3}{\partial\theta_1^{2}\partial\theta_2}\ln c(u,v)
& = &   
\frac{8\sin^2(2\pi u)\sin^2(2\pi v)\cos(2\pi u)\cos(2\pi v)}{c^3(u,v)};
\\
\frac{\partial ^3}{\partial\theta_1\partial\theta_2^{2}}\ln c(u,v)
& = &   
\frac{8\sin(2\pi u)\sin(2\pi v)\cos^2(2\pi u)\cos^2(2\pi v)}{c^3(u,v)}.
\end{eqnarray*}
Moreover, $c(u,v)>0$ (according to the condition $2$) and is the density of an absolutely continuous copula $C(u,v)$ and therefore continuous on $[0,1]^2$.\\
It follows that all partial derivatives are continuous within the parameter set.

\item 
We have :
\begin{eqnarray*}
\mathbb{E}_\Theta\left[\left(\frac{\partial}{\partial\theta_1}\ln c(u,v)\right)^2\right]
&=& \int_{[0,1]^2} \frac{4\sin^2(2\pi u)\sin^2(2\pi v)}{c(u,v)}dudv \\
&<&\infty ,
\end{eqnarray*} 
because $M<c(u,v)<2$ on $[0,1]^2$ and the numerator is continuous and therefore integrable. Similarly for  
$\displaystyle \mathbb{E}_\Theta\left[\left(\frac{\partial}{\partial\theta_2}\ln c(u,v)\right)^2\right]$.

and 
$\displaystyle \frac{\partial ^3}{\partial\theta_1^{2}\partial\theta_2}\ln c(u,v)
 =    
\frac{8\sin(2\pi u)\sin(2\pi v)\cos^2(2\pi u)\cos^2(2\pi v)}{c^3(u,v)}$,\\
we know that $M<c(u,v)<2$, so  
\begin{eqnarray*}
& & \frac{1}{2} < \frac{1}{c(u,v)} < \frac{1}{M}\\
&i.e& \frac{1}{8} < \frac{1}{c^3(u,v)} < \frac{1}{M^3}\\
&i.e& 1 < \frac{\partial ^3}{\partial\theta_1^{2}\partial\theta_2}\ln c(u,v) < \frac{8}{M^3}.
\end{eqnarray*}
Let $K=\frac{8}{M^3}$  then we have $\displaystyle \vert \frac{\partial ^3}{\partial\theta_1^{2}\partial\theta_2}\ln c(u,v) \vert \leq K$,\\
and so $\displaystyle \mathbb{E}_\Theta\left[\underset{\Theta\in A'}{\sup}\lvert\frac{\partial^3}{\partial\theta_1^{2}\partial\theta_2}\ln c(u,v)\lvert\right]<\infty$.\\ 
And similarly with $\displaystyle \mathbb{E}_\Theta\left[\underset{\Theta\in A'}{\sup}\lvert\frac{\partial^3}{\partial\theta_2^{2}\partial\theta_1}\ln c(u,v)\lvert\right]$.
\item The quantity 
\begin{eqnarray*}
\sigma_{i,j}=\mathbb{E}_\Theta\left[\frac{\partial}{\partial\theta_i}\ln c(u,v)\frac{\partial}{\partial\theta_j}\ln c(u,v)\right]
\end{eqnarray*}
forms a non-singular matrix $I_n(\Theta)$.\\
Thus, we have :
\begin{eqnarray*}
\sigma_{1,1}=\mathbb{E}_\Theta\left[\frac{\partial}{\partial\theta_1}\ln c(u,v)\frac{\partial}{\partial\theta_1}\ln c(u,v)\right] = \int_{[0,1]^2} \dfrac{4\sin^2(2\pi u)\sin^2(2\pi v)}{c(u,v)},
\end{eqnarray*}
\begin{eqnarray*}
\sigma_{2,2}=\mathbb{E}_\Theta\left[\frac{\partial}{\partial\theta_2}\ln c(u,v)\frac{\partial}{\partial\theta_2}\ln c(u,v)\right] = \int_{[0,1]^2} \dfrac{4\cos^2(2\pi u)\cos^2(2\pi v)}{c(u,v)},
\end{eqnarray*}
\begin{eqnarray*}
\sigma_{1,2}&=&\sigma_{2,1}=\mathbb{E}_\Theta\left[\frac{\partial}{\partial\theta_1}\ln c(u,v)\frac{\partial}{\partial\theta_2}\ln c(u,v)\right]\\ 
&=& \int_{[0,1]^2} \dfrac{4\sin(2\pi u)\sin(2\pi v)\cos(2\pi u)\cos(2\pi v)}{c(u,v)}.
\end{eqnarray*}
We know that $\displaystyle \frac{1}{1+x} = \sum_{n=0}^{\infty}(-x)^n \quad \text{for} -1\leq x \leq 1$,\\
now 
\begin{eqnarray*}
 0 < c(u,v) < 2
&\Rightarrow& -1 < c(u,v)-1 < 1\\
&\Rightarrow&  -1 < 2\theta_1\sin(2\pi u)\sin(2\pi v) + 2\theta_2\cos(2\pi u)\cos(2\pi v) < 1.
\end{eqnarray*}
So
{\small
\begin{eqnarray*}
\sigma_{1,1}&=& 4\int_{0}^{1}\int_{0}^{1} \dfrac{\sin^2(2\pi u)\sin^2(2\pi v)}{c(u,v)}\sum_{n=0}^{\infty}(-1)^n(2\theta_1\sin(2\pi u)\sin(2\pi v) + 2\theta_2\cos(2\pi u)\cos(2\pi v))^ndudv\\
&=& 4\int_{0}^{1}\int_{0}^{1} \dfrac{\sin^2(2\pi u)\sin^2(2\pi v)}{c(u,v)}\sum_{k=0}^{\infty}(-1)^k\sum_{l=0}^{k} C_{k}^{l}(2\theta_1)^l\sin^l(2\pi u)\sin^l(2\pi v)\\ &\times& (2\theta_2)^{k-l}\cos^{k-l}(2\pi u)\cos^{k-l}(2\pi v)dudv\\
&=& 4\sum_{k=0}^{\infty}\sum_{l=0}^{k}(-1)^k C_{k}^{l}2^k\theta_{1}^{l}\theta_{2}^{k-l} \int_{0}^{1}\int_{0}^{1} \sin^{l+2}(2\pi u)\sin^{l+2}(2\pi v) \cos^{k-l}(2\pi u)\cos^{k-l}(2\pi v)dudv \\
&=& 4\sum_{k=0}^{\infty}\sum_{l=0}^{k}(-1)^k C_{k}^{l}2^k\theta_{1}^{l}\theta_{2}^{k-l} \left( A_{k,l}\right)^2,
\end{eqnarray*}
}
with $\displaystyle A_{k,l}=\int_{0}^{1} \sin^{l+2}(2\pi x) \cos^{k-l}(2\pi x)dx$.\\
Similarly for the other cases, we have 
\begin{eqnarray*}
\sigma_{2,2}&=& 4\sum_{k=0}^{\infty}\sum_{l=0}^{k}(-1)^k C_{k}^{l}2^k\theta_{1}^{l}\theta_{2}^{k-l} \left( B_{k,l}\right)^2,
\end{eqnarray*}
with $\displaystyle B_{k,l}=\int_{0}^{1} \sin^{l}(2\pi x) \cos^{k-l+2}(2\pi x)dx$.
We also have :
\begin{eqnarray*}
\sigma_{1,2}= \sigma_{2,1}
= 4\sum_{k=0}^{\infty}\sum_{l=0}^{k}(-1)^k C_{k}^{l}2^k\theta_{1}^{l}\theta_{2}^{k-l} \left( C_{k,l}\right)^2,
\end{eqnarray*}
with $\displaystyle C_{k,l}=\int_{0}^{1} \sin^{l+1}(2\pi x) \cos^{k-l+1}(2\pi x)dx$.\\
Let us determine $A_{k,l}, B_{k,l}$ and $C_{k,l}$.

\begin{itemize}
\item[$(i)$] $\displaystyle A_{k,l}=\int_{0}^{1} \sin^{l+2}(2\pi x) \cos^{k-l}(2\pi x)dx$\\
-- If $l$ is odd then there exists $p$ natural number such that $l=2p+1$. Thus\\
$\displaystyle A_{k,2p+1}=\int_{0}^{1} \sin^{2p+3}(2\pi x) \cos^{k-2p-1}(2\pi x)dx$ and according to the King's formula, we have :
\begin{eqnarray*}
A_{k,2p+1}
&=&
\int_{0}^{1} \sin^{2p+3}(2\pi x) \cos^{k-2p-1}(2\pi x)dx \\
&=&
\int_{0}^{1} (-1)^{2p+3}\sin^{2p+3}(2\pi x) \cos^{k-2p-1}(2\pi x)dx \\
&=& -A_{k,2p+1},
\end{eqnarray*}
Thus $A_{k,2p+1}=0$.

-- If $k$ and $l$ are even, then there exist $p$ and $q$ natural numbers such that $k=2q$ and $l=2p$. We have :
\begin{eqnarray*}
A_{2q,2p}
&=&
\int_{0}^{1} \sin^{2p+2}(2\pi x) \cos^{2q-2p}(2\pi x)dx \\
&=&
\int_{0}^{1} \sin^{2p+1}(2\pi x)\sin(2\pi x) \cos^{2q-2p}(2\pi x)dx.
\end{eqnarray*}
Let $u=\sin^{2p+1}(2\pi x), \qquad u'=2\pi(2p+1)\cos(2\pi x)\sin^{2p}(2\pi x)$\\
and $v'= \sin(2\pi x) \cos^{2q-2p}(2\pi x), \qquad v=-\frac{1}{2\pi(2q-2p+1)}\cos^{2q-2p+1}(2\pi x)$\\
We obtain :
\begin{eqnarray*}
A_{2q,2p}
&=&
\frac{2p + 1}{2q-2p+1}\int_{0}^{1} \sin^{2p}(2\pi x) \cos^{2q-2p+2}(2\pi x)dx \\
&=&
\frac{2p + 1}{2q-2p+1}A_{2q+2,2p} \\
\frac{A_{2q,2p}}{A_{2q+2,2p}}
&=&
\frac{2p + 1}{2q-2p+1}.
\end{eqnarray*}
By telescopic product, we have
\begin{eqnarray*}
\prod_{k=0}^{q-1}\left(  \frac{A_{2k,2p}}{A_{2k+2,2p}} \right) 
&=&
\prod_{k=0}^{q-1}\left( \frac{2p + 1}{2k-2p+1} \right) \\
\frac{A_{0,2p}}{A_{2q,2p}} 
&=&
\frac{(2p + 1)^q}{\prod_{k=0}^{q-1}\left( 2k-2p+1 \right)} \\
\frac{A_{0,2p}}{A_{2q,2p}} 
&=&
\frac{(2p + 1)^q}{ (-2p+1)(-2p+3)\cdots (2q-2p-3)(2q-2p-1)} \\
A_{2q,2p} 
&=&
\frac{ (-2p+1)(-2p+3)\cdots (2q-2p-3)(2q-2p-1)}{(2p + 1)^q} A_{0,2p},
\end{eqnarray*}
for 
\begin{eqnarray*}
A_{0,2p}
=
\int_{0}^{1} \sin^{2p+2}(2\pi x) \cos^{-2p}(2\pi x)dx 
=
\int_{0}^{1} \frac{\sin^{2p+2}(2\pi x)}{ \cos^{2p}(2\pi x)}dx 
\end{eqnarray*}
Let $u=\sin^{2p+1}(2\pi x), \qquad u'=2\pi(2p+1)\cos(2\pi x)\sin^{2p}(2\pi x)$\\
and $v'= \dfrac{\sin(2\pi x)}{ \cos^{2p}(2\pi x)}, \qquad v=-\dfrac{1}{2\pi(2p-1)\cos^{2p-1}(2\pi x)}$\\
We obtain :
\begin{eqnarray*}
A_{0,2p}
&=&
-\frac{2p + 1}{2p-1}\int_{0}^{1} \frac{\sin^{2p}(2\pi x)}{ \cos^{2p-2}(2\pi x)}dx \\
&=&
-\frac{2p + 1}{2p-1} A_{0,2p-2}\\
\frac{A_{0,2p}}{A_{0,2p-2}}
&=&
-\frac{2p + 1}{2p-1}.
\end{eqnarray*}
By telescopic product, we have :
\begin{eqnarray*}
\prod_{k=0}^{p}\left(  \frac{A_{0,2k}}{A_{0,2k-2}} \right) 
&=&
\prod_{k=0}^{p}\left( -\frac{2k + 1}{2k-1} \right) \\
\frac{A_{0,2p}}{A_{0,0}} 
&=&
(-1)^p(2p + 1) \\
A_{0,2p} 
&=&
(-1)^p(2p + 1) \qquad \text{because $A_{0,0}=1$}.
\end{eqnarray*}
It follows that 
\begin{eqnarray*}
A_{2q,2p} 
&=&
(-1)^p\frac{ (-2p+1)(-2p+3)\cdots (2q-2p-3)(2q-2p-1)}{(2p + 1)^{q-1}}.
\end{eqnarray*}
Hence
{\normalsize
\begin{eqnarray*}
 A_{k,l}=
\begin{cases}
\displaystyle (-1)^p\frac{ (-2p+1)(-2p+3)\cdots (2q-2p-3)(2q-2p-1)}{(2p + 1)^{q-1}}
& \text{if\quad $k=2q$ and $l=2p$} \vspace{0.5cm}\\
\displaystyle 0
& \text{otherwise}.
\end{cases}
\end{eqnarray*}
}

\item[$(ii)$] $\displaystyle B_{k,l}=\int_{0}^{1} \sin^{l}(2\pi x) \cos^{k-l+2}(2\pi x)dx$.

-- If $l$ is odd then there exists a natural number $p$ such that $l=2p+1$. Thus\\
$\displaystyle B_{k,2p+1}=\int_{0}^{1} \sin^{2p+1}(2\pi x) \cos^{k-2p+1}(2\pi x)dx$ and according to King's formula, we have :
\begin{eqnarray*}
B_{k,2p+1}
&=&
\int_{0}^{1} \sin^{2p+1}(2\pi x) \cos^{k-2p+1}(2\pi x)dx \\
&=&
\int_{0}^{1} (-1)^{2p+1}\sin^{2p+1}(2\pi x) \cos^{k-2p+1}(2\pi x)dx \\
&=& -B_{k,2p+1}.
\end{eqnarray*}
So $B_{k,2p+1}=0$.

-- If $k$ and $l$ are even, then there are $p$ and $q$ natural numbers such that $k=2q$ and $l=2p$. We have :

$\displaystyle B_{2q,2p}=\int_{0}^{1} \sin^{2p}(2\pi x) \cos^{2q-2p+2}(2\pi x)dx$ and by identification with $A_{2q,2p}$, we see that $q$ has taken the value $q+1$ and $p$ has taken the value $p-1$ in $B_{2q,2p}$.\\
So   
\begin{eqnarray*}
B_{2q,2p} 
&=&
(-1)^{p-1}\frac{ (-2p+3)(-2p+5)\cdots (2q-2p+1)(2q-2p+3)}{(2p - 1)^{q}}.
\end{eqnarray*}
Hence
{\normalsize
\begin{eqnarray*}
 B_{k,l} =
\begin{cases}
\displaystyle (-1)^{p-1}\frac{ (-2p+3)(-2p+5)\cdots (2q-2p+1)(2q-2p+3)}{(2p - 1)^{q}}
& \text{if\quad $k=2q$ and $l=2p$} \vspace{0.5cm}\\
\displaystyle 0
& \text{otherwise}.
\end{cases}
\end{eqnarray*}
}

\item[$(iii)$] $\displaystyle C_{k,l}=\int_{0}^{1} \sin^{l+1}(2\pi x) \cos^{k-l+1}(2\pi x)dx$

-- If $l$ is even, then there exists a natural number $p$ such that $l=2p$ and\\
$\displaystyle C_{k,2p}=\int_{0}^{1} \sin^{2p+1}(2\pi x) \cos^{k-2p+1}(2\pi x)dx=0$ \quad from the above.

-- If $k$ and $l$ are odd, then there are $p$ and $q$ natural numbers such that $k=2q+1$ and $l=2p+1$.\\ We have

$\displaystyle C_{2q+1,2p+1}=\int_{0}^{1} \sin^{2p+2}(2\pi x) \cos^{2q-2p+1}(2\pi x)dx$.

Let $u=\sin^{2p+1}(2\pi x), \qquad u'=2\pi(2p+1)\cos(2\pi x)\sin^{2p}(2\pi x)$\\
and $v'=\sin(2\pi x)\cos^{2q-2p+1}(2\pi x), \quad v=-\frac{1}{2\pi(2q-2p+2)}\cos^{2q-2p+2}(2\pi x)$\\
We obtain :
\begin{eqnarray*}
C_{2q+1,2p+1}
&=&
\frac{2p + 1}{2q-2p+2}\int_{0}^{1} \sin^{2p}(2\pi x) \cos^{2q-2p+3}(2\pi x)dx \\
&=&
\frac{2p + 1}{2q-2p+2}C_{2q+1,2p-1} \\
\frac{C_{2q+1,2p+1}}{C_{2q+1,2p-1}}
&=&
\frac{2p + 1}{2q-2p+2}.
\end{eqnarray*}
By telescopic product, we have :
\begin{eqnarray*}
\prod_{k=1}^{p}\left(  \frac{C_{2q+1,2k+1}}{C_{2q+1,2k-1}} \right) 
&=&
\prod_{k=1}^{p}\left( \frac{2k + 1}{2q-2k+2} \right) \\
\frac{C_{2q+1,2p+1}}{C_{2q+1,1}} 
&=&
\frac{(2p + 1)!}{2^p(2q)(2q-2)\cdots(2q-2p+4)(2q-2p+2)}\\
C_{2q+1,2p+1} 
&=&
\frac{(2p + 1)!}{2^p(2q)(2q-2)\cdots(2q-2p+4)(2q-2p+2)}C_{2q+1,1}.
\end{eqnarray*}
Let us determine $C_{2q+1,1}$\\
We have :
\begin{eqnarray*}
C_{2q+1,1}
&=&
\int_{0}^{1} \sin^{2}(2\pi x) \cos^{2q+1}(2\pi x)dx\\
\end{eqnarray*}

Let us proceed by a change of variables :\\
Let 
$u = 2\pi x$, so $dx = \frac{du}{2\pi}$\\
For $x = 0, u = 0$ and for $x = 1, u = 2\pi$\\
The integral $C_{2q+1,1}$ then transforms as follows :

\begin{equation*}
C_{2q+1,1} = \frac{1}{2\pi} \int_{0}^{2\pi} \sin^{2}(u) \cos^{2q+1}(u) \, du
\end{equation*}

By exploiting symmetry and periodicity, we evaluate the contribution over the period $[0, 2\pi]$, examine the behavior of the term of interest in the first quadrant $\left[0, \frac{\pi}{2}\right]$, and generalize it using the Beta function.

By restricting the domain of integration to the first quadrant $\left[0, \frac{\pi}{2}\right]$, we have:
\begin{equation*}
\int_{0}^{2\pi} \sin^{s}(u) \cos^{t}(u) \, du = 4 \int_{0}^{\pi/2} \sin^{s}(u) \cos^{t}(u) \, du
\end{equation*}

The integral $C_{2q+1,1}$ can then be rewritten as follows :
\begin{eqnarray*}
C_{2q+1,1} &=& \frac{4}{2\pi} \int_{0}^{\pi/2} \sin^{2}(u) \cos^{2q+1}(u) \, du \\
&=& \frac{2}{\pi} \int_{0}^{\pi/2} \sin^{2}(u) \cos^{2q+1}(u) \, du
\end{eqnarray*}

Using the well-known identity that relates trigonometric integrals to the Beta function $B(x, y)$ and the Gamma function $\Gamma(z)$, we have :
\begin{equation*}
\int_{0}^{\pi/2} \sin^{s}(u) \cos^{t}(u) \, du = \frac{1}{2} B\left(\frac{s+1}{2}, \frac{t+1}{2}\right) = \frac{\Gamma\left(\frac{s+1}{2}\right) \Gamma\left(\frac{t+1}{2}\right)}{2 \, \Gamma\left(\frac{s+t+2}{2}\right)}
\end{equation*}

By identifying the exponents, we have : $s=2$ and $t=2q+1$

The arguments of the gamma function are then :
\begin{equation*}
\frac{s+1}{2} = \frac{3}{2}
\end{equation*}

\begin{equation*}
\frac{t+1}{2} = \frac{(2q + 1) + 1}{2} = q + 1
\end{equation*}

\begin{equation*}
\frac{s+t+2}{2} = \frac{2 + (2q + 1) + 2}{2} = q + \frac{5}{2}
\end{equation*}

Thus,
\begin{equation*}
\int_{0}^{\pi/2} \sin^{2}(u) \cos^{2q+1}(u) \, du = \frac{\Gamma\left(\frac{3}{2}\right) \Gamma\left(q + 1\right)}{2 \, \Gamma\left(q + \frac{5}{2}\right)}
\end{equation*}

Which gives the integral $C_{2q+1,1}$ as follows :
\begin{eqnarray*}
C_{2q+1,1}
&=& \frac{2}{\pi} \int_{0}^{\pi/2} \sin^{2}(u) \cos^{2q+1}(u) \, du \\
&=& \frac{2 \, \Gamma\left(\frac{3}{2}\right) \Gamma\left(q + 1\right)}{2\pi \, \Gamma\left(q + \frac{5}{2}\right)}\\
&=& \frac{\Gamma\left(\frac{3}{2}\right) \Gamma\left(q + 1\right)}{\pi \, \Gamma\left(q + \frac{5}{2}\right)}\\
\end{eqnarray*}

We know that \\

$\Gamma\left(\frac{3}{2}\right)=\Gamma\left(\frac{1}{2}+1\right)=\frac{1}{2}\Gamma\left(\frac{1}{2}\right)=\frac{1}{2}\sqrt{\pi}$ and $\Gamma\left(q + 1\right)=q\Gamma\left(q\right)$.\\

Hence 
 
\begin{eqnarray*}
C_{2q+1,1}
= \frac{\frac{1}{2}\sqrt{\pi} \, q \Gamma\left(q\right)}{\pi \, \Gamma\left(q + \frac{5}{2}\right)}= \frac{q \Gamma\left(q\right)}{2\sqrt{\pi} \, \Gamma\left(q + \frac{5}{2}\right)}
\end{eqnarray*}

Substituting $C_{2q+1,1}$ into the expression for $C_{2q+1,2p+1}$, we obtain :
\begin{eqnarray*}
C_{2q+1,2p+1} 
&=&
\frac{(2p + 1)!}{2^p(2q)(2q-2)\cdots(2q-2p+4)(2q-2p+2)}C_{2q+1,1}\\
&=&
\frac{q \Gamma\left(q\right)(2p + 1)!}{2\sqrt{\pi} \, \Gamma\left(q + \frac{5}{2}\right)2^p(2q)(2q-2)\cdots(2q-2p+4)(2q-2p+2)}\\
&=&
\frac{(2p + 1)! \, \Gamma\left(q\right)}{4\times 2^p(2q-2)\cdots(2q-2p+4)(2q-2p+2) \, \sqrt{\pi} \, \Gamma\left(q + \frac{5}{2}\right)}\\
&=&
\frac{(2p + 1)! \, \Gamma\left(q\right)}{2^{p+2}(2q-2)\cdots(2q-2p+4)(2q-2p+2) \, \sqrt{\pi} \, \Gamma\left(q + \frac{5}{2}\right)}.
\end{eqnarray*}

Hence 
{\normalsize
\begin{eqnarray*}
 C_{k,l} =
\begin{cases}
\displaystyle \frac{(2p + 1)! \, \Gamma\left(q\right)}{2^{p+2}(2q-2)\cdots(2q-2p+4)(2q-2p+2) \, \sqrt{\pi} \, \Gamma\left(q + \frac{5}{2}\right)}
& \text{if\quad $k=2q+1$ and $l=2p+1$} \vspace{0.5cm}\\
\displaystyle 0
& \text{otherwise}.
\end{cases}
\end{eqnarray*}
}

\end{itemize}
Given that $\sigma_{1,1}$ and $\sigma_{2,2}$ are non-zero, it follows that $\det(I_n(\Theta))=\sigma_{1,1}\sigma_{2,2}$ is non-zero and therefore Fisher's information matrix is invertible.\\
Thus the fifth condition and hence the proof.
\end{enumerate}
\subsection{About Proposition \ref{components}}

The proof of this proposition is based on that of the proposition 4.1 of \cite{LonglaMous}, which is proved for a parameter vector of length $4$. 
It is therefore clear that the variance-covariance matrix is a special case of the 
proposition 4.1 of \cite{LonglaMous}, with a parameter vector of length $2$.

\bibliography{bibliography}

\begin{appendices}

\section{R code for this paper}\label{secA1}

{\color{blue}$\#$ Code for graph and contour of interest copula}

\begin{verbatim}
##charger la librairie des copules
library(Copula)
#Define copula case1
u <- seq(0, 1, length.out = 40)
v <- seq(0, 1, length.out = 40)
u12 <- expand.grid("u[1]" = u, "u[1]" = v)
theta[1] <- 0.1
theta[2] <- 0.3
cop <- u12[,1]*u12[,2]+(2*theta[1]/4*(pi)^2)*(cos(2*pi*u12[,1])-1)*
(cos(2*pi*u12[,2])-1) +(2*theta[2]/4*(pi)^2)*sin(2*pi*u12[,1])*
sin(2*pi*u12[,2])
val.cop <- cbind(u12, "cop(u[1], u[2])" = cop)
###plot
wireframe2(val.cop, xlab="u", ylab="v", zlab="C(u,v)", col = "blue", 
type = "l", lwd=3)
###contour
contourplot2(val.cop, xlim = 0:1, ylim = 0:1, xlab="u", ylab="v", 
col = "red")
\end{verbatim}

{\color{blue}$\#$ for graph and contour of interest copula density}

\begin{verbatim}
##charger la librairie des copules
library(Copula)
#Define copula density
u <- seq(0, 1, length.out = 40)
v <- seq(0, 1, length.out = 40)
u12 <- expand.grid("u[1]" = u, "u[1]" = v)
theta[1] <- 0.1
theta[1] <- 0.3
copd <- 1+2*theta[1]*sin(2*pi*u12[,1])*sin(2*pi*u12[,2])
+2*theta[2]*cos(2*pi*u12[,1])*cos(2*pi*u12[,2])
val.copd <- cbind(u12, "cop(u[1], u[2])" = copd)
###plot
wireframe2(val.copd, xlab="u", ylab="v", zlab="c(u,v)", 
col = "blue", lwd=3)
###contour
contourplot2(val.copd, xlim = 0:1, ylim = 0:1, xlab="u", ylab="v", 
col = "red")

\end{verbatim}

{\color{blue}$\#$ Code for MLE}

See the published version. 

{\color{blue}$\#$ Code for LME}

See the published version. 

\end{appendices}

\end{document}